\documentclass{amsart}
\usepackage{amssymb, amsmath,bm}

\usepackage{color}
\usepackage{graphicx} 
\usepackage{multirow, array}
\usepackage{float} 
\usepackage[english]{babel} 
\usepackage[dvipsnames]{xcolor}

\newtheorem{theorem}{Theorem}[section]
\newtheorem{definition}[theorem]{Definition}
\newtheorem{lemma}[theorem]{Lemma}
\newtheorem{proposition}[theorem]{Proposition}
\newtheorem{remark}[theorem]{Remark}
\newtheorem{corollary}[theorem]{Corollary}

\newtheorem*{maintheorem}{Main Theorem}

\def\spannew{\operatorname{span}}
\def\ve{\varepsilon}

\begin{document}
\title{Homogeneous Lorentzian four-manifolds and Lie groups}
\author[Garc\'ia-R\'io, Guti\'errez-Rodr\'iguez, Rodríguez-Gigirey, V\'azquez-Lorenzo]{E. Garc\'ia-R\'io, I.  Guti\'errez-Rodr\'iguez, R. Rodríguez-Gigirey,\\R. V\'azquez-Lorenzo}
\address{EGR: CITMAga, University of Santiago de Compostela, 15782 Santiago de Compostela, Spain}
\email{eduardo.garcia.rio@usc.es}
\address{IDGR: CITMAga,  University of Vigo, 36005 Pontevedra, Spain}
\email{ixchel.dzohara.gutierrez.rodriguez@uvigo.es}
\address{RRG: IES Fuentesnuevas, 24411 Ponferrada, Spain}
\email{rosalia.rodvil@educa.jcyl.es}
\address{RVL: IES de Ribadeo Dionisio Gamallo, 27700 Ribadeo,  Spain}
\email{ravazlor@edu.xunta.gal}

\begin{abstract}
We show that every four-dimensional homogeneous Lorentzian manifold is either locally symmetric or locally isometric to a Lorentzian Lie group, a homogeneous plane wave or a non-reductive homogeneous space. 
As an application, we complete the classification of non-trivial conformally Einstein homogeneous Lorentzian four-manifolds.

\end{abstract}
\maketitle

\section{Introduction}

A classical result of Sekigawa~\cite{Sekigawa} states that every three-dimensional homogeneous Riemannian manifold is locally symmetric or locally isometric to a Lie group with a left-invariant metric. This alternative reduces the analysis of three-dimensional homogeneous geometries to algebraic computations on metric Lie algebras, or to the well-understood list of symmetric spaces, and it endows the universal cover with a group structure (except for the products $\mathbb{S}^2(c)\times\mathbb{R}$), which has been decisive in the study of minimal and constant mean curvature surfaces.

In dimension four the Riemannian alternative persists: building on the classification initiated by Ishihara~\cite{Ishihara}, B\'erard-Bergery~\cite{B81} showed that every homogeneous Riemannian four-manifold is either locally symmetric or locally isometric to a Lie group endowed with a left-invariant metric. Combined with Jensen's result that homogeneous Einstein four-manifolds are locally symmetric~\cite{Jensen}, this reduces many geometric problems on homogeneous four-manifolds to left-invariant metrics on four-dimensional Lie groups.

The analogous statement fails in Lorentzian geometry already in dimension three, and the obstruction comes from plane waves. A three-dimensional plane wave locally admits Brinkmann coordinates $(x^+,x^-,x)$ in which
\[
g=2dx^+\circ dx^-+a(x^+)x^2 dx^+\circ dx^++dx\circ dx ,
\]
where $\circ$ denotes the symmetric product, $\alpha\circ\beta=\frac{1}{2}(\alpha\otimes\beta+\beta\otimes\alpha)$. The non-flat homogeneous ones are the Cahen--Wallach symmetric spaces~\cite{Cahen-Wallach}, with $a(x^+)=\lambda\neq0$, and the \emph{singular} homogeneous plane waves, with $a(x^+)=c/(x^+)^2$ and $c\neq0$, which are defined on the half-space $x^+>0$. A Cahen--Wallach space is locally isometric to a Lie group equipped with a left-invariant Lorentzian metric (a \emph{Lorentzian Lie group}, for short) if and only if $\lambda>0$, and a singular wave is locally isometric to a Lorentzian Lie group if and only if $1+4c\geq0$~\cite[Theorems~1.1 and~1.4]{Zeghib}.

Calvaruso~\cite[Theorem~1.1]{Calvaruso} showed that every geodesically complete homogeneous Lorentzian three-manifold is either locally symmetric or locally isometric to a Lorentzian Lie group. Allout, Belkacem and Zeghib~\cite[Theorem~1.8]{Zeghib} removed the completeness assumption and showed that the singular waves with $1+4c<0$ are the only homogeneous Lorentzian three-manifolds which are neither locally symmetric nor locally isometric to a Lorentzian Lie group. Since the singular waves are not geodesically complete~\cite[Theorem~1.7]{Zeghib}, this explains the completeness assumption in~\cite{Calvaruso}. Hence, in dimension three, the Riemannian alternative survives in the Lorentzian setting only after a family of singular plane waves has been added to the picture. The aim of this paper is to settle the four-dimensional Lorentzian case.

\subsection{Main result}\label{se:main-results}
Throughout this paper, Lorentzian metrics have signature $(-+++)$. A Lorentzian manifold $(M,g)$ is \emph{homogeneous} if its isometry group acts transitively on $M$, and \emph{locally homogeneous} if for any $p,q\in M$ there is a local isometry mapping $p$ to $q$. Two Lorentzian manifolds $(M,g)$ and $(M',g')$ are \emph{locally homothetic} if $(M,g)$ is locally isometric to $(M',\lambda g')$ for some constant $\lambda>0$. Our main result reads as follows.

\begin{maintheorem}
Let $(M,g)$ be a four-dimensional homogeneous Lorentzian manifold. Then $(M,g)$ is locally symmetric or locally isometric to a Lorentzian Lie group, unless it is locally isometric to one of the following spaces, where $(x^+,x^-,x^1,x^2)$ denote the coordinates of $\mathbb{R}^4$:
\begin{enumerate}
	\item[(a)] the half-space $x^+>0$ with the metric
	\[
	g_{a_1,a_2}=2dx^+\circ dx^-+\frac{a_1(x^1)^2+a_2(x^2)^2}{(x^+)^2}\,dx^+\circ dx^++dx^1\circ dx^1+dx^2\circ dx^2,
	\]
	where $a_1\neq a_2$ and $\min\{a_1,a_2\}<-\frac14$;
	\item[(b)] the half-space $x^2>0$, denoted by $\mathbb{R}^4_+$, with a metric homothetic to
	\[
	g_\kappa=\frac{1}{(x^2)^2}\Big(2dx^+\circ dx^-+\big(\kappa(x^2)^2-(x^1)^2\big)dx^+\circ dx^++dx^1\circ dx^1+dx^2\circ dx^2\Big),
	\]
	where $\kappa\neq-1$.
\end{enumerate}
Moreover, none of the spaces in~(a) and~(b) is locally symmetric or locally isometric to a Lorentzian Lie group.
\end{maintheorem}

The Main Theorem is the four-dimensional Lorentzian counterpart of the results of Sekigawa and B\'erard-Bergery, and it should be compared with the three-dimensional result in~\cite{Zeghib}. The spaces in~(a) are singular homogeneous plane waves without transverse rotation in the classification of Blau and O'{}Loughlin~\cite[Section~2.4]{BO03} (see Section~\ref{se:ondas-planas-gl}), and they play the role of the singular waves with $1+4c<0$ in dimension three, with the same threshold $-\frac14$. In contrast, the homogeneous plane waves with non-zero transverse rotation, as well as the locally conformally flat ones, are always locally isometric to Lorentzian Lie groups (Proposition~\ref{pr:plane-waves}).

The metrics $g_\kappa$ have no counterpart in dimension three. Up to homothety and local isometry, they are the invariant Lorentzian metrics of the non-reductive homogeneous space of type A3 with $\varepsilon=1$ in the classification of Fels and Renner~\cite[Theorem~2.3]{FR}, which we denote by (A3$_+$), and the expression in~(b) shows that they are conformal to Cahen--Wallach symmetric spaces. They have constant sectional curvature for $\kappa=-1$, which is why this value is excluded in~(b), and they are pairwise non-homothetic for $\kappa\neq-1$ (Corollary~\ref{co:kappa-essential}). Moreover, while the spaces in~(a) are geodesically incomplete, $(\mathbb{R}^4_+,g_\kappa)$ is geodesically complete if and only if $\kappa<0$ (Proposition~\ref{pr:gkappa-complete}). Hence, in contrast with the three-dimensional case~\cite{Calvaruso}, geodesic completeness does not restore the alternative in dimension four. Furthermore, the spaces in~(a) with $a_1+a_2=0$ are Ricci-flat, so, unlike in the Riemannian case~\cite{Jensen}, there are homogeneous Einstein Lorentzian four-manifolds which are neither locally symmetric nor locally isometric to a Lorentzian Lie group. Finally, the locally symmetric spaces which are not locally isometric to a Lorentzian Lie group are described in Proposition~\ref{pr:loc-sym}.

Recall that a homogeneous space $G/H$ is \emph{reductive} if the Lie algebra of $G$ admits an $\operatorname{Ad}(H)$-invariant complement to the Lie algebra of $H$. As a consequence of the Main Theorem, the metrics $g_\kappa$ are the only obstruction to reductivity in dimension four.

\begin{corollary}\label{co:C}
A four-dimensional homogeneous Lorentzian manifold is locally isometric to a reductive homogeneous space if and only if it is not locally homothetic to $(\mathbb{R}^4_+,g_\kappa)$ for any $\kappa\neq-1$.
\end{corollary}

\subsection{Application: conformally Einstein metrics}\label{se:intro-CE}
The Main Theorem reduces many questions on four-dimensional homogeneous Lorentzian manifolds to locally symmetric spaces, homogeneous plane waves, the metrics $g_\kappa$, and Lorentzian Lie groups  (see~\cite{AT} and~\cite{GRV-ppwave} for a description of left-invariant Lorentzian metrics on four-dimensional Lie groups). We illustrate this with a problem which can be completely solved in this way. A Lorentzian manifold is \emph{conformally Einstein} if its conformal class contains a (possibly locally defined) Einstein metric. The problem of determining the conformally Einstein metrics goes back to Brinkmann~\cite{Bri0}. Einstein metrics, locally conformally flat metrics and plane waves~\cite{Leistner} are conformally Einstein, and, following~\cite{TransfGroups}, we say that a conformally Einstein manifold is \emph{non-trivial} if it is neither Einstein, nor locally conformally flat, nor a plane wave. The non-trivial conformally Einstein left-invariant Lorentzian metrics on four-dimensional Lie groups have been determined, and the complete list is given in~\cite[Section~3.1]{TransfGroups}. The Main Theorem extends this classification to all homogeneous spaces.

\begin{corollary}\label{co:CE}
A four-dimensional homogeneous Lorentzian manifold is non-trivial conformally Einstein if and only if it is locally homothetic to $(\mathbb{R}^4_+,g_\kappa)$ for some $\kappa\neq-1$, or to one of the left-invariant Lorentzian metrics on four-dimensional Lie groups listed in~\cite[Section~3.1]{TransfGroups}.
\end{corollary}

In particular, up to homothety, the metrics $g_\kappa$ with $\kappa\neq-1$ are the only non-trivial conformally Einstein homogeneous Lorentzian four-manifolds which are not locally isometric to a Lorentzian Lie group.

\subsection{Relation with previous work}\label{se:previous}
Locally, a homogeneous space is described by the pair $(\mathfrak{g},\mathfrak{h})$ formed by the Lie algebra of a transitive group of isometries and its isotropy subalgebra. The pairs describing four-dimensional homogeneous Lorentzian manifolds with non-trivial isotropy were locally classified by Komrakov~\cite{Komrakov} (see also~\cite{Castrillon-DGA}) and, independently, by Hicks~\cite{Hicks}. Calvaruso and Zaeim~\cite{CZ-Monatsh} approached the question considered here through the Segre type of the Ricci operator. They showed, partly by inspection of Komrakov's list, that a four-dimensional locally homogeneous Lorentzian manifold whose Ricci operator is not of Segre type $[1(1,2)]$ or $[(11,2)]$ is either Ricci-parallel or locally isometric to a Lorentzian Lie group~\cite[Main Theorem]{CZ-Monatsh}, and for these two Segre types they gave non-reductive examples which are not Ricci-parallel and which they regarded as not locally isometric to a Lie group~\cite[Theorem~6.1]{CZ-Monatsh}. The Main Theorem sharpens this result: the four-dimensional homogeneous Lorentzian manifolds which are neither Ricci-parallel nor locally isometric to a Lorentzian Lie group are exactly the spaces in~(a) with $a_1+a_2\neq0$ and the spaces in~(b), and all of them are of Segre type $[(11,2)]$ (Remark~\ref{re:CZ}). In particular, the alternative between Ricci-parallel spaces and Lorentzian Lie groups also holds for Segre type $[1(1,2)]$.

Non-reductive homogeneous spaces are a new phenomenon in dimension four, since every homogeneous pseudo-Riemannian manifold of dimension at most three with connected isotropy group is reductive~\cite[Theorem~2.1 and Corollary~4.4]{FR}. The four-dimensional ones were classified by Fels and Renner~\cite[Theorem~2.3]{FR}, and explicit coordinate expressions for their invariant metrics were given by Calvaruso, Fino and Zaeim~\cite[Theorem~3.2]{CFZ}. It was pointed out in~\cite[Remark~2.4]{CSV} that all the Lorentzian ones but (A3$_+$) are locally isometric to a Lorentzian Lie group (see also Propositions~\ref{pr: null admissible non-reductive} and~\ref{pr: two null admissible non-reductive}), while the latter case was not settled there. Corollary~\ref{co:C} settles it: the invariant Lorentzian metrics of (A3$_+$) which do not have constant sectional curvature are not locally isometric to any reductive homogeneous space, and hence to no Lorentzian Lie group. Consequently, the examples in~\cite[Theorem~6.1]{CZ-Monatsh} are locally isometric to Lorentzian Lie groups unless they are of type (A3$_+$).

Finally, Proposition~\ref{pr:plane-waves} determines the homogeneous plane waves which are locally isometric to a Lorentzian Lie group, and for each of them it exhibits such Lie groups explicitly. For Cahen--Wallach spaces, the corresponding result is due to Alekseevsky and Galaev, in arbitrary dimension~\cite[Proposition~5]{AGalaev} (their matrix $B$ corresponds to $-A_0$ in our notation). They also gave a criterion for general homogeneous plane waves in terms of a system of algebraic equations~\cite[Proposition~4]{AGalaev}. Proposition~\ref{pr:plane-waves} provides the explicit answer in dimension four, for regular and singular waves with arbitrary transverse rotation, and equation~\eqref{eq:pw-matrix} plays the role of that system.

\subsection{Strategy of the proof and organization}\label{se:strategy-intro}
Our proof of the Main Theorem does not rely on the classifications in~\cite{Komrakov,Hicks}. Instead, we use structural arguments based on the action of the isotropy algebra on $\mathfrak{g}$, which cover at once all the pairs $(\mathfrak{g},\mathfrak{h})$ with a given isotropy algebra. The key notion is that of an admissible complement of the isotropy algebra (Definition~\ref{de:admissible}), i.e., a complementary subalgebra, which gives a Lorentzian Lie group, or a complement $\tilde{\mathfrak m}$ with $[\tilde{\mathfrak m},\tilde{\mathfrak m}]\subset\mathfrak h$, which gives a locally symmetric space. The main step is Theorem~\ref{main:homogeneous}, stated in Section~\ref{se:strategy}, which shows that every four-dimensional homogeneous Lorentzian manifold is locally isometric to a Lorentzian Lie group, a locally symmetric space or a homogeneous plane wave, or locally homothetic to some $g_\kappa$. Its proof also explains where the exceptions come from. Isotropy algebras of dimension at least three are handled by means of the invariance of the Weyl and Ricci tensors (Section~\ref{se:higher-dimensional}). If the isotropy algebra contains a boost or a loxodromic element, then the adjoint action of this element on $\mathfrak{g}$ is diagonalizable over $\mathbb{C}$, and the space is locally symmetric or locally isometric to a Lorentzian Lie group (Section~\ref{se:real}). If the isotropy is spanned by a spatial rotation, there is a single non-admissible pair, which contains $\mathfrak{so}(3)$ and gives rise to the products $\mathbb{S}^2\times N$, as in the Riemannian case (Section~\ref{se:rotation}). The genuinely Lorentzian exceptions come from null rotations (Section~\ref{se:null}), which act nilpotently and fix a null direction, so that non-reductive pairs and plane waves may occur.

The Main Theorem then follows from Theorem~\ref{main:homogeneous} in two steps. First, the realizability of homogeneous plane waves as Lorentzian Lie groups is decided by means of their Lie algebra of Killing vector fields (Section~\ref{se:ondas-planas-gl}). Second, the metrics $g_\kappa$ with $\kappa\neq-1$ are shown not to be locally isometric to any reductive homogeneous space (Section~\ref{se:gkappa}). The proofs of the main results are completed in Section~\ref{se:proofs}, which also describes the isotropy of the exceptional spaces and the locally symmetric spaces that are not locally isometric to a Lorentzian Lie group.

\section{Preliminaries}\label{se:strategy}
Let $(M,g)$ be a locally homogeneous Lorentzian four-manifold. By the pseudo-Riemannian version of Singer's theorem~\cite[Section~3, Proposition~3.3]{Pecastaing}, every point $p$ has a connected neighborhood $U$ whose Lie algebra $\mathfrak{g}$ of Killing vector fields acts transitively on $U$. Moreover, the isotropy subalgebra $\mathfrak{h}$ acts faithfully on $T_pM\cong\mathfrak{g}/\mathfrak{h}$, and the pair $(\mathfrak{g},\mathfrak{h})$, together with the induced invariant Lorentzian inner product on $\mathfrak{g}/\mathfrak{h}$, determines the germ of $(M,g)$ at $p$~\cite[p.~34]{Komrakov}. Let $G$ be the simply connected Lie group with Lie algebra $\mathfrak{g}$, and let $H$ be its connected Lie subgroup with Lie algebra $\mathfrak{h}$. Since $\mathfrak{h}$ has codimension four in $\mathfrak{g}$, the subgroup $H$ is closed in $G$~\cite[p.~614]{Mostow}, so $(M,g)$ is locally isometric to the homogeneous space $G/H$ endowed with a $G$-invariant Lorentzian metric (see~\cite[Theorem~2.5]{Dumitrescu}). Since the Main Theorem and Corollaries~\ref{co:C} and~\ref{co:CE} only concern properties which are invariant under local isometries, they also hold for locally homogeneous Lorentzian four-manifolds.

From now on, let $(M,g)$ be a connected homogeneous Lorentzian four-manifold and let $G$ be a connected
Lie subgroup of the isometry group $\operatorname{Iso}(M, g)$ acting transitively on $M$. Then $M = G/H$,
where $H=G_o$ is the isotropy group of a point $o\in M$. Let $\mathfrak{g}$ and $\mathfrak{h}$ be the Lie algebras of $G$ and $H$.

In general, by a \emph{pair} we mean a Lie algebra $\mathfrak{g}$ together with a subalgebra $\mathfrak{h}$ of codimension four whose action on $\mathfrak{g}/\mathfrak{h}$ is faithful and preserves a Lorentzian inner product. Two pairs are \emph{isomorphic} if there is an isomorphism between the Lie algebras mapping one subalgebra onto the other. The homogeneous spaces \emph{corresponding} to a pair are the spaces $G/H$ as above whose Lie algebras form that pair, endowed with a $G$-invariant Lorentzian metric.

\subsection{Real subalgebras of $\mathfrak{so}(1,3)$}\label{se:subalgebras}
Recall that an isometry of a connected pseudo-Riemannian manifold is determined by its value and its differential at a single point. Hence the isotropy representation of $H$ on $T_oM$ is faithful, and we regard $\mathfrak{h}$ as a subalgebra of $\mathfrak{so}(T_oM)\cong\mathfrak{so}(1,3)$.
To describe the possible isotropy subalgebras, fix a basis $\{\ell,n,z_1,z_2\}$ of $T_oM$ with non-zero products $\langle\ell,n\rangle=1$ and $\langle z_i,z_j\rangle=\delta_{ij}$. Consider the skew-adjoint endomorphisms $B$ (boost), $J$ (spatial rotation) and $N_1$, $N_2$ (null rotations about $\ell$) whose only non-zero values on the basis are
\[
B\ell=\ell,\ Bn=-n;\quad Jz_1=z_2,\ Jz_2=-z_1;\quad N_in=z_i,\ N_iz_i=-\ell\quad (i=1,2).
\]
Up to conjugation in $O(1,3)$, the non-trivial proper
subalgebras of $\mathfrak{so}(1, 3)$ are as follows~\cite[Theorem~6.4]{Hall}.

If $\dim\mathfrak{h}=1$, then $\mathfrak{h}$ is generated by a null rotation $N_1$ (parabolic element), by a spatial rotation $J$ (elliptic element), or by $B+\mu J$ with $\mu\geq0$ (a pure boost, or hyperbolic element, if $\mu=0$, and a loxodromic element otherwise).
If $\dim\mathfrak{h}=2$, then $\mathfrak{h}$ is spanned by $\{B,J\}$, by $\{B,N_1\}$ or by $\{N_1,N_2\}$.
If $\dim\mathfrak{h}=3$, then $\mathfrak{h}$ is either $\mathfrak{so}(3)$, the stabilizer of a unit timelike vector, or $\mathfrak{so}(2,1)$, the stabilizer of a unit spacelike vector, or it is spanned by $\{B+\mu J,N_1,N_2\}$ with $\mu\geq0$, or by $\{J,N_1,N_2\}$ (the Euclidean algebra $\mathfrak{e}(2)$).

The endomorphisms $B$, $J$, $N_1$, $N_2$ span the stabilizer $\mathfrak{sim}(2)$ of the null line $\mathbb{R}\ell$, which is the only four-dimensional subalgebra, and there are no five-dimensional subalgebras. On the other hand, if $\dim\mathfrak{h}=0$, then $(M,g)$ is locally isometric to a Lorentzian Lie group. Hence we shall focus on the case $\dim\mathfrak{h}\geq1$ (see Section~\ref{se:reduction}).

\begin{remark}\label{re:Petrov}\rm
The isotropy algebra annihilates the Weyl tensor at each point, so it is contained in the stabilizer of the Weyl tensor in $\mathfrak{so}(1,3)$. This stabilizer is trivial if the Weyl tensor is of Petrov type I, II or III, while it is conjugate to $\spannew\{B,J\}$ for type D and to $\spannew\{N_1,N_2\}$ for type N (see~\cite[Theorem~10.3]{Hall}). In particular, the stabilizer of a non-zero Weyl tensor has dimension at most two, and a four-dimensional homogeneous Lorentzian manifold whose Weyl tensor is of type I, II or III has trivial isotropy, so it is locally isometric to a Lorentzian Lie group. Moreover, spaces whose isotropy contains a boost, a loxodromic element or a spatial rotation are of type D or O, while those whose isotropy is generated by null rotations are of type N or O. In particular, the exceptional spaces in the Main Theorem are of type N.
\end{remark}

\subsection{Invariant metrics and the Nomizu map}\label{se:Nomizu}
Let $G/H$ be as above, with projection $\pi\colon G\to G/H$ and origin $o=\pi(e)$. Since $G/H$ is locally isometric to its covering $G/H_0$, where $H_0$ is the identity component of $H$, we may assume that $H$ is connected. Then the $G$-invariant metrics on $G/H$ correspond to the $\operatorname{ad}(\mathfrak{h})$-invariant inner products on $\mathfrak{g}/\mathfrak{h}\cong T_o(G/H)$.
This condition only depends on the action of the isotropy on $\mathfrak{g}/\mathfrak{h}$, so all the pairs whose isotropy acts in the same way have the same $G$-invariant metrics.
Throughout this paper, if $\{e_i,u_1,\dots,u_4\}$ is a basis of $\mathfrak{g}$ with $\mathfrak{h}=\operatorname{span}\{e_i\}$, we denote by $\{u^1,\dots,u^4\}$ the basis of $(\mathfrak{g}/\mathfrak{h})^*$ dual to the images of $u_1,\dots,u_4$, and we write the $G$-invariant metrics in terms of the symmetric products $u^i\circ u^j$.

A decomposition $\mathfrak{g}=\mathfrak{h}\oplus\mathfrak{m}$ is said to be \emph{reductive} if $[\mathfrak{h},\mathfrak{m}]\subset\mathfrak{m}$. In this case $d\pi_e$ identifies $\mathfrak{m}$ with $T_o(G/H)$, the $G$-invariant metrics correspond to the $\operatorname{ad}(\mathfrak{h})$-invariant inner products $\langle\cdot,\cdot\rangle$ on $\mathfrak{m}$, and the Levi-Civita connection and the curvature can be computed algebraically by means of the \emph{Nomizu map} $\Lambda:\mathfrak g\to\mathfrak{so}(\mathfrak m)$~\cite[Chapter~X, Theorem~3.3]{KN}, which is defined by
\begin{equation}\label{eq:Nomizu}
\Lambda(X)Y=\tfrac12[X,Y]_{\mathfrak m}+U(X,Y),\quad X,Y\in\mathfrak m,\qquad\Lambda(X)=\operatorname{ad}(X)|_{\mathfrak m},\quad X\in\mathfrak h,
\end{equation}
where $U:\mathfrak m\times\mathfrak m\to\mathfrak m$ is the symmetric bilinear map determined by $2\langle U(X,Y),Z\rangle=\langle[Z,X]_{\mathfrak m},Y\rangle+\langle X,[Z,Y]_{\mathfrak m}\rangle$. For $X\in\mathfrak g$, let $X^*$ be the fundamental vector field of the action of $G$, which is a Killing vector field satisfying $X^*_o=d\pi_e(X)$, and recall that $[X^*,Y^*]=-[X,Y]^*$. The Levi-Civita connection $\nabla$ is described by
\begin{equation}\label{eq:LCfund}
(\nabla_XY^*)_o=\Lambda(Y)X,\qquad X\in\mathfrak m,\ Y\in\mathfrak g,
\end{equation}
and, for a $G$-invariant tensor field $T$ and $X\in\mathfrak m$, one has $(\nabla_XT)_o=\Lambda(X)\cdot T_{o}$, where $\Lambda(X)$ acts as a derivation.

We consider the curvature tensor given by $R(X,Y)=\nabla_{[X,Y]}-[\nabla_X,\nabla_Y]$, and the Ricci tensor $\rho(X,Y)=\operatorname{tr}\{Z\mapsto R(X,Z)Y\}$. Then, for $X,Y,Z,W\in\mathfrak m$,
\begin{equation}\label{eq:curv}
R(X,Y)=\Lambda([X,Y]_{\mathfrak m})+\operatorname{ad}([X,Y]_{\mathfrak h})|_{\mathfrak m}-[\Lambda(X),\Lambda(Y)],
\end{equation}
\begin{equation}\label{eq:nablaR}
(\nabla_XR)(Y,Z)W=[\Lambda(X),R(Y,Z)]W-R(\Lambda(X)Y,Z)W-R(Y,\Lambda(X)Z)W .
\end{equation}
In particular, if $[\mathfrak m,\mathfrak m]\subset\mathfrak h$, then $\Lambda(X)=0$ for all $X\in\mathfrak m$, so $\nabla R=0$ and $G/H$ is locally symmetric. Moreover, a subspace $V\subset\mathfrak m$ with $[\mathfrak h,V]\subset V$ extends to a $G$-invariant distribution on $G/H$, which, by~\eqref{eq:LCfund}, is parallel if and only if $\Lambda(X)V\subset V$ for all $X\in\mathfrak m$.

\subsubsection{pp-waves and plane waves} A Lorentzian manifold $(M,g)$ is a \emph{pp-wave} if it admits a parallel null vector field $\ell$ and, moreover, it is transversally flat, i.e., $R(X,Y)=0$ for all $X,Y\in\ell^\perp$ (which we abbreviate as $R(\ell^\perp,\ell^\perp)=0$).
A pp-wave is a \emph{plane wave} if the covariant derivative of the curvature tensor satisfies $\nabla_{\ell^\perp}R=0$.

Let $(M,g)=G/H$ be a homogeneous Lorentzian four-manifold, and assume that there exists a null line $\ell_o\subset\mathfrak{m}$ with $\Lambda(X)\ell_o\subset\ell_o$ for all $X\in\mathfrak g$. Then $\ell_o$ extends to a parallel $G$-invariant null line field $\ell$, and $(M,g)$ is a pp-wave with respect to $\ell$ if and only if $R(X,Y)=0$ as an endomorphism of $\mathfrak{m}$ for all $X,Y\in \ell_o^\perp$ and $\operatorname{Im}\operatorname{Ric}_o\subset\ell_o$~\cite[Propositions~5.2 and~6.11]{Leistner}, where $\operatorname{Ric}_o\colon\mathfrak{m}\to\mathfrak{m}$ is the Ricci operator at the origin. Indeed, these two conditions guarantee that $\ell$ is locally spanned by a parallel null vector field, since $R(X,Y)\xi=-d\alpha(X,Y)\xi$ whenever $\nabla\xi=\alpha\otimes\xi$ for a local section $\xi$ of $\ell$. Moreover, if $(M,g)$ is a pp-wave, then it is a plane wave if and only if, in addition, $\nabla_XR=0$ for all $X\in \ell_o^\perp$.

\subsection{Admissible complements}\label{se:Lie}
The two mechanisms which produce Lorentzian Lie groups and locally symmetric spaces do not require the pair $(\mathfrak{g},\mathfrak{h})$ to be reductive.

Assume first that there exists a subalgebra $\tilde{\mathfrak{m}}$ of $\mathfrak{g}$ such that $\mathfrak{g}=\mathfrak{h}\oplus\tilde{\mathfrak{m}}$ (not necessarily a reductive decomposition), and let $\tilde{M}$ be the connected Lie subgroup of $G$ with Lie algebra $\tilde{\mathfrak{m}}$. The restriction $\Phi$ of $\pi$ to $\tilde M$ is equivariant with respect to the left translations of $\tilde M$ and the action of $\tilde M$ on $G/H$, and $d\Phi_e=d\pi_e|_{\tilde{\mathfrak{m}}}$ is an isomorphism, since $\ker d\pi_e=\mathfrak{h}$. Hence $\Phi^*g$ is a left-invariant Lorentzian metric on $\tilde M$ and $\Phi$ is a local isometry, so, since $G$ acts transitively, $(G/H,g)$ is locally isometric to the Lorentzian Lie group $(\tilde M,\Phi^*g)$.

On the other hand, a complement $\tilde{\mathfrak m}$ of $\mathfrak h$ with $[\tilde{\mathfrak m},\tilde{\mathfrak m}]\subset\mathfrak h$ turns out to be automatically $\operatorname{ad}(\mathfrak h)$-invariant.

	\begin{lemma}\label{le: symmetric complement}
		Let $\tilde{\mathfrak{m}}$ be a vector space complement of $\mathfrak{h}$ in $\mathfrak{g}$ with $[\tilde{\mathfrak{m}},\tilde{\mathfrak{m}}]\subset\mathfrak{h}$. Then $\tilde{\mathfrak{m}}$ is $\operatorname{ad}(\mathfrak{h})$-invariant, so $\mathfrak{g}=\mathfrak{h}\oplus\tilde{\mathfrak{m}}$ is a reductive decomposition and $(M,g)$ is locally symmetric.
	\end{lemma}

	\begin{proof}
		For $h\in\mathfrak{h}$ and $x\in\tilde{\mathfrak{m}}$ write $[h,x]=\phi_h(x)+c_h(x)$, with $\phi_h(x)\in\tilde{\mathfrak{m}}$ and $c_h(x)\in\mathfrak{h}$. Then $\phi_h$ is the isotropy representation of $h$ on $\mathfrak{g}/\mathfrak{h}\cong\tilde{\mathfrak{m}}$ (Section~\ref{se:subalgebras}). It is skew-adjoint with respect to the inner product on $\tilde{\mathfrak{m}}$ induced by $g$, and it vanishes only if $h=0$.
		Since $[\tilde{\mathfrak{m}},\tilde{\mathfrak{m}}]\subset\mathfrak{h}$, the $\tilde{\mathfrak{m}}$-component of the Jacobi identity $[h,[x,y]]=[[h,x],y]+[x,[h,y]]$, for $x,y\in\tilde{\mathfrak{m}}$, reduces to $\phi_{c_h(x)}(y)=\phi_{c_h(y)}(x)$.
		Hence $\langle\phi_{c_h(x)}(y),z\rangle$ is symmetric in $x,y$ and skew-symmetric in $y,z$, so it vanishes for all $x,y,z\in\tilde{\mathfrak{m}}$. Therefore $\phi_{c_h(x)}=0$ and $c_h(x)=0$, i.e., $[\mathfrak{h},\tilde{\mathfrak{m}}]\subset\tilde{\mathfrak{m}}$, and $(M,g)$ is locally symmetric by Section~\ref{se:Nomizu}.
	\end{proof}

\begin{definition}\label{de:admissible}\rm
A vector space complement $\tilde{\mathfrak{m}}$ of $\mathfrak{h}$ in $\mathfrak{g}$ is called \emph{admissible} if either it is a subalgebra of $\mathfrak{g}$, or it satisfies $[\tilde{\mathfrak{m}},\tilde{\mathfrak{m}}]\subset\mathfrak{h}$. In the latter case we say that $\tilde{\mathfrak{m}}$ is a \emph{symmetric complement}. The pair $(\mathfrak{g},\mathfrak{h})$ is called \emph{admissible} if it admits an admissible complement, and \emph{reductive} if $\mathfrak{h}$ admits an $\operatorname{ad}(\mathfrak{h})$-invariant complement in $\mathfrak{g}$, which, since $H$ is connected, means that $G/H$ is a reductive homogeneous space.
\end{definition}

Both properties depend on the pair $(\mathfrak{g},\mathfrak{h})$ alone, and not on the choice of the $G$-invariant metric. By the above, if the pair is admissible, then $(M,g)$ is locally isometric to a Lorentzian Lie group or, by Lemma~\ref{le: symmetric complement}, locally symmetric.

A sufficient condition for reductivity is given by the following lemma, which is used in Sections~\ref{se:real} and~\ref{se:rotation}. In particular, if $\mathfrak{h}=\spannew\{e_1\}$ and $e_1$ acts on $\mathfrak{g}/\mathfrak{h}$ as a boost, a spatial rotation or a loxodromic element, then the pair $(\mathfrak{g},\mathfrak{h})$ is reductive, so non-reductive pairs with one-dimensional isotropy can only occur for null rotations (Section~\ref{se:null-non-reductive}).

\begin{lemma}\label{le: reductive}
Let $(\mathfrak{g},\mathfrak{h})$ be a pair with $\mathfrak{h}=\spannew\{e_1\}$ such that the endomorphism of $\mathfrak{g}/\mathfrak{h}$ induced by $\operatorname{ad}(e_1)$ is diagonalizable over $\mathbb{C}$. Then $\operatorname{ad}(e_1)$ is diagonalizable over $\mathbb{C}$ on $\mathfrak{g}$. In particular, the pair $(\mathfrak{g},\mathfrak{h})$ is reductive.
\end{lemma}

\begin{proof}
Let $\pi\colon\mathfrak{g}\to\mathfrak{g}/\mathfrak{h}$ be the projection and let $\bar A$ be the endomorphism of $\mathfrak{g}/\mathfrak{h}$ induced by $\operatorname{ad}(e_1)$, so that $\pi\circ\operatorname{ad}(e_1)=\bar A\circ\pi$. Let $\mathfrak{g}=\mathfrak{g}_0\oplus\mathfrak{g}'$ be the Fitting decomposition of $\operatorname{ad}(e_1)$, where $\mathfrak{g}_0\supset\mathfrak{h}$ is the generalized eigenspace for the eigenvalue $0$ and $\operatorname{ad}(e_1)$ is invertible on $\mathfrak{g}'$. Then $\pi$ maps $\mathfrak{g}_0$ into the generalized eigenspace of $\bar A$ for the eigenvalue $0$, which equals $\ker\bar A$ since $\bar A$ is diagonalizable, so $\operatorname{ad}(e_1)$ maps $\mathfrak{g}_0$ into $\mathfrak{h}$. Moreover, $\pi$ is injective on $\mathfrak{g}'$ and identifies it with an $\bar A$-invariant subspace of $\mathfrak{g}/\mathfrak{h}$, so $\operatorname{ad}(e_1)$ is diagonalizable over $\mathbb{C}$ on $\mathfrak{g}'$, and $\mathfrak{g}'\neq0$, since otherwise $\bar A=0$, contradicting the faithfulness of the isotropy representation.

Now, assume that $\operatorname{ad}(e_1)$ does not vanish on $\mathfrak{g}_0$, so that $[e_1,x]=e_1$ for some $x\in\mathfrak{g}_0$, and let $u$ be an eigenvector of $\operatorname{ad}(e_1)$ in the complexification of $\mathfrak{g}'$, with eigenvalue $\lambda\neq0$. Then the Jacobi identity gives $(\operatorname{ad}(e_1)-\lambda\operatorname{Id})[x,u]=\lambda u$, so $[x,u]$ belongs to the generalized eigenspace of $\operatorname{ad}(e_1)$ for the eigenvalue $\lambda$ but not to the eigenspace, which contradicts the diagonalizability of $\operatorname{ad}(e_1)$ on $\mathfrak{g}'$.
Therefore $\operatorname{ad}(e_1)$ vanishes on $\mathfrak{g}_0$, it is diagonalizable over $\mathbb{C}$ on $\mathfrak{g}=\mathfrak{g}_0\oplus\mathfrak{g}'$, and the sum of $\mathfrak{g}'$ and any complement of $\mathfrak{h}$ in $\mathfrak{g}_0$ is an $\operatorname{ad}(\mathfrak{h})$-invariant complement of $\mathfrak{h}$.
\end{proof}

\subsection{The reduction theorem}\label{se:reduction}
The main step in the proof of the Main Theorem is the following result.

\begin{theorem}\label{main:homogeneous}
Let $(M,g)$ be a four-dimensional homogeneous Lorentzian manifold. Then $(M,g)$ is locally isometric to a Lorentzian Lie group, to a locally symmetric space or to a homogeneous plane wave, or it is locally homothetic to $(\mathbb{R}^4_+,g_\kappa)$ with $\kappa\neq-1$, where $g_\kappa$ is the metric in the Main Theorem~(b).
\end{theorem}

Sections~\ref{se:higher-dimensional}--\ref{se:null} are devoted to the proof of Theorem~\ref{main:homogeneous}, which is completed in Section~\ref{se:proofs} using Proposition~\ref{pr:gkappa-realization}. By Section~\ref{se:subalgebras}, it suffices to consider the case $\dim\mathfrak{h}\geq1$. Isotropy of dimension at least three is treated in Section~\ref{se:higher-dimensional}. If $1\leq\dim\mathfrak{h}\leq2$, then, up to conjugation and a change of basis of $\mathfrak{h}$, the isotropy acts on $\mathfrak{g}/\mathfrak{h}$ as one of the seven subalgebras in the lower part of Table~\ref{ta:summary}, and the proofs in Sections~\ref{se:real},~\ref{se:rotation} and~\ref{se:null} follow the same pattern.
We choose a basis $\{e_i,u_1,\dots,u_4\}$ of $\mathfrak{g}$ adapted to the action of the isotropy, with $\mathfrak{h}=\operatorname{span}\{e_i\}$.
Since each $\operatorname{ad}(e_i)$ is a derivation of $\mathfrak{g}$, this action restricts the possible brackets $[u_i,u_j]$, and some of them can be normalized by adding suitable multiples of the $e_i$ to the $u_j$.
The Jacobi identity then gives a polynomial system in the remaining structure constants, and solving it case by case we construct an admissible complement $\tilde{\mathfrak{m}}$ of $\mathfrak{h}$, except for the pairs which are given explicitly in the statements or shown to give rise to plane waves.
The outcome is summarized in Table~\ref{ta:summary}, where ``Lie group'' means that $(M,g)$ is locally isometric to a Lorentzian Lie group.

\begin{table}[H]
\centering
\small
\renewcommand{\arraystretch}{1.2}
\begin{tabular}{@{}lll@{}}
\hline
Isotropy on $\mathfrak{g}/\mathfrak{h}$ & Outcome & Reference\\
\hline
$\dim\mathfrak{h}\geq4$ & constant sectional curvature & Sect.~\ref{se:higher-dimensional}\\
$\mathfrak{so}(3)$, $\mathfrak{so}(2,1)$ & locally symmetric & Sect.~\ref{se:higher-dimensional}\\
$\spannew\{B+\mu J,N_1,N_2\}$ & constant sectional curvature & Sect.~\ref{se:higher-dimensional}\\
$\mathfrak{e}(2)$ & locally symmetric or plane wave & Prop.~\ref{prop:e2-recurrent}\\
\hline
$\spannew\{B\}$ & Lie group & Prop.~\ref{pr: boost admissible}\\
$\spannew\{B+\mu J\}$, $\mu>0$ & Lie group & Prop.~\ref{pr: loxodromic admissible}\\
$\spannew\{B,J\}$ & locally symmetric & Prop.~\ref{pr: boost rotation admissible}\\
$\spannew\{B,N_1\}$ & Lie group & Prop.~\ref{pr: boost null admissible}\\
$\spannew\{J\}$ & Lie group or locally symmetric & Prop.~\ref{pr: rotation admissible}\\
$\spannew\{N_1\}$, reductive & Lie group or plane wave & Prop.~\ref{pr: null admissible}\\
$\spannew\{N_1\}$, non-reductive & Lie group or homothetic to $g_\kappa$ & Props.~\ref{pr: null admissible non-reductive},~\ref{pr:gkappa-realization}\\
$\spannew\{N_1,N_2\}$, reductive & plane wave & Prop.~\ref{pr: two null admissible}\\
$\spannew\{N_1,N_2\}$, non-reductive & Lie group & Prop.~\ref{pr: two null admissible non-reductive}\\
\hline
\end{tabular}
\medskip
\caption{Four-dimensional homogeneous Lorentzian manifolds by isotropy type.}\label{ta:summary}
\end{table}

\section{Isotropy of dimension at least three}\label{se:higher-dimensional}

Let $p\in M$, let $\{\ell,n,z_1,z_2\}$ be a basis of $T_pM$ as in Section~\ref{se:subalgebras}, and let $B$, $J$, $N_1$, $N_2$ be the corresponding endomorphisms. By Section~\ref{se:subalgebras}, every subalgebra $\mathfrak{h}$ of $\mathfrak{so}(1,3)$ with $\operatorname{dim}\mathfrak{h}\geq 3$, other than $\mathfrak{so}(1,3)$ itself, is conjugate to one of the following subalgebras, whose invariant symmetric bilinear forms $S$ are as indicated:
\begin{enumerate}
	\item[(i)] $\mathfrak{so}(V)$ for a subspace $V=v^\perp$, where $v$ is a non-null vector, i.e., $\mathfrak{so}(3)$ if $v$ is timelike and $\mathfrak{so}(2,1)$ if $v$ is spacelike, with $S=\alpha\,g+\beta\,v^\flat\otimes v^\flat$;

	\item[(ii)] the Euclidean algebra $\mathfrak{e}(2)=\operatorname{span}\{ J,N_1,N_2\}$, with $S=\alpha\,g+\beta\,\ell^\flat\otimes\ell^\flat$, and every invariant bilinear form, symmetric or not, is of this form;

	\item[(iii)] $\mathfrak{h}_\mu=\operatorname{span}\{ B+\mu J, N_1,N_2\}$, with $\mu\geq0$, or $\mathfrak{sim}(2)=\operatorname{span}\{ B, J, N_1, N_2\}$, with $S =\alpha\,g$.
\end{enumerate}
The forms listed are invariant, since $\mathfrak{h}$ consists of skew-adjoint endomorphisms, and these annihilate $v$ in case~(i) and $\ell$ in case~(ii). A direct computation in the basis $\{\ell,n,z_1,z_2\}$ shows that there are no others.

Let $M=G/H$ be a four-dimensional Lorentzian homogeneous space whose isotropy algebra $\mathfrak{h}\subset\mathfrak{so}(T_pM)\cong\mathfrak{so}(1,3)$ satisfies $\operatorname{dim}\mathfrak{h}\geq 3$. Since the Weyl tensor at $p$ is $\mathfrak{h}$-invariant and the stabilizer in $\mathfrak{so}(1,3)$ of a non-zero Weyl tensor has dimension at most two (Remark~\ref{re:Petrov}), $M$ is locally conformally flat (see also~\cite[Theorem~10.4]{Hall}). Moreover, the Ricci tensor is also $\mathfrak{h}$-invariant, so it is of the form $S$ in the corresponding case above. If $\mathfrak{h}=\mathfrak{so}(1,3)$ or $\mathfrak{h}$ is as in~(iii), then $\rho=\alpha\,g$, and $M$ has constant sectional curvature, since it is Einstein and locally conformally flat. In case~(i), the Ricci operator $\operatorname{Ric}=\alpha\operatorname{Id}+\beta\,v\otimes v^\flat$ is diagonalizable with real eigenvalues, so $M$ is locally symmetric, since every locally conformally flat homogeneous semi-Riemannian manifold whose Ricci operator is diagonalizable with real eigenvalues is locally symmetric~\cite[Theorem~2.3]{Honda-Tsukada}. Hence we restrict our analysis to case~(ii), in which $\mathfrak{h}=\mathfrak{e}(2)$.

\begin{proposition}\label{prop:e2-recurrent}
	Let $M$ be a four-dimensional Lorentzian homogeneous space whose isotropy algebra is $\mathfrak{e}(2)$. Then $M$ is locally conformally flat, and it is either locally symmetric or a plane wave.
\end{proposition}
\begin{proof}
	We already know that $M$ is locally conformally flat. By case~(ii), the Ricci tensor satisfies $\rho=\alpha\,g+\beta\,\ell^\flat\otimes\ell^\flat$ at each point, where $\alpha$ is constant, since the scalar curvature $\tau=4\alpha$ is constant, and whether $\beta$ vanishes does not depend on the point. If $\beta=0$, then $M$ is Einstein and locally conformally flat, hence of constant sectional curvature. If $\beta\neq 0$, then, after rescaling $\ell$, one can write locally $\rho-\alpha\,g=\varepsilon\,\ell^\flat\otimes\ell^\flat$ with $\varepsilon=\pm1$ and $\ell$ a smooth null vector field, which is unique up to sign.

This vector field is recurrent. Indeed, let $X$ be a Killing vector field defined on an open set. Since $\mathcal{L}_X\rho=0$ and $\mathcal{L}_Xg=0$, one has $\mathcal{L}_X(\ell^\flat\otimes\ell^\flat)=0$, which forces $\mathcal{L}_X\ell^\flat=0$, and hence $\mathcal{L}_X(\nabla\ell^\flat)=\nabla(\mathcal{L}_X\ell^\flat)=0$, as $\mathcal{L}_X$ commutes with $\nabla$. If moreover $X_p=0$, then $(\mathcal{L}_XT)_p=A_X\cdot T_p$ for every tensor field $T$, where $A_X$ is the endomorphism of $T_pM$ given by $Y\mapsto[X,Y]_p$. Therefore the bilinear form $(\nabla\ell^\flat)_p$ is invariant under the isotropy algebra $\mathfrak{h}_p\cong\mathfrak{e}(2)$ at $p$, which fixes $\ell_p$. By case~(ii) above, $(\nabla\ell^\flat)_p=\nu_1\,g_p+\nu_2\,\ell_p^\flat\otimes\ell_p^\flat$ for some $\nu_1,\nu_2\in\mathbb{R}$, and $\nu_1=0$, since $(\nabla\ell^\flat)(Y,\ell)=g(\nabla_Y\ell,\ell)=\tfrac12Y\big(g(\ell,\ell)\big)=0$ for every vector field $Y$. As $p$ is arbitrary,
\begin{equation}\label{eq:l-recurrent}
	\nabla\ell^\flat=f\,\ell^\flat\otimes\ell^\flat
\end{equation}
for a smooth function $f$, i.e., $\nabla_X\ell=\tilde\omega(X)\ell$ with $\tilde\omega=f\ell^\flat$.

	We now show that $\alpha=0$. On the one hand, $\nabla_X\ell=\tilde\omega(X)\ell$ gives $R(X,Y)\ell=-d\tilde\omega(X,Y)\ell$. On the other hand, the Schouten tensor is $P=\tfrac12\big(\varepsilon\,\ell^\flat\otimes\ell^\flat+\tfrac{\alpha}{3} g\big)$, with associated endomorphism $\mathcal{P}$, and, since $M$ is locally conformally flat, with the sign convention of Section~\ref{se:Nomizu} one has
	\[
	R(X,Y)Z=P(X,Z)Y+g(X,Z)\mathcal{P}Y-g(Y,Z)\mathcal{P}X-P(Y,Z)X ,
	\]
	so that $R(X,Y)\ell=\tfrac{\alpha}{3}\big(\ell^\flat(X)Y-\ell^\flat(Y)X\big)$.
	In particular, $R(n,z_1)\ell=\tfrac{\alpha}{3}\,z_1$ for a local frame $\{\ell,n,z_1,z_2\}$ as above, which is proportional to $\ell$ only if $\alpha=0$.

	Consequently $\rho=\varepsilon\,\ell^\flat\otimes\ell^\flat$, $P=\tfrac\varepsilon2\ell^\flat\otimes\ell^\flat$ and
	\[
	R(X,Y)Z=\tfrac{\varepsilon}{2}\Big(\ell^\flat(X)\ell^\flat(Z)Y-\ell^\flat(Y)\ell^\flat(Z)X+g(X,Z)\ell^\flat(Y)\ell-g(Y,Z)\ell^\flat(X)\ell\Big),
	\]
	which depends linearly on $\ell^\flat\otimes\ell^\flat$, with coefficients depending only on $g$. Since $\nabla_X(\ell^\flat\otimes\ell^\flat)=2f\,\ell^\flat(X)\,\ell^\flat\otimes\ell^\flat$ by~\eqref{eq:l-recurrent}, it follows that $\nabla_XR=2f\,\ell^\flat(X)\,R$.
	Hence $\ell$ spans a parallel null line field, $\operatorname{Im}\operatorname{Ric}\subset\ell$, $R(X,Y)=0$ for all $X,Y\in\ell^\perp$, and $\nabla_XR=0$ for $X\in\ell^\perp$, so $M$ is a plane wave by the criterion recalled in Section~\ref{se:Nomizu}.
\end{proof}

Summarizing, if $\dim\mathfrak{h}\geq3$, then $(M,g)$ is locally symmetric or a locally conformally flat plane wave.

\section{Isotropy containing a boost or a loxodromic element}\label{se:real}
In this section $1\leq\dim\mathfrak{h}\leq2$ and the isotropy contains an element acting with a non-zero real eigenvalue, i.e., a boost or a loxodromic element, so it acts on $\mathfrak{g}/\mathfrak{h}$ as $\spannew\{B\}$, $\spannew\{B+\mu J\}$ with $\mu>0$, $\spannew\{B,J\}$ or $\spannew\{B,N_1\}$. The adjoint action of this element is diagonalizable over $\mathbb{C}$ on $\mathfrak{g}$ (Lemmas~\ref{le: reductive} and~\ref{le: reductive two}), and the corresponding eigenspace decomposition of $\mathfrak{g}$ allows us to construct an admissible complement in all cases.

If $\dim\mathfrak{h}=2$, then $\mathfrak{h}=\spannew\{e_1,e_2\}$, where, up to conjugation and a change of basis of $\mathfrak{h}$, $e_1$ and $e_2$ act on $\mathfrak{g}/\mathfrak{h}$ as $B$ and $J$, or as $B$ and $N_1$. Since the isotropy representation is faithful, $[B,J]=0$ and $[B,N_1]=N_1$, the subalgebra $\mathfrak{h}$ is abelian in the first case, while $[e_1,e_2]=e_2$ in the second one. The following analogue of Lemma~\ref{le: reductive} holds.

\begin{lemma}\label{le: reductive two}
Let $(\mathfrak{g},\mathfrak{h})$ be a pair with $\mathfrak{h}=\spannew\{e_1,e_2\}$, where $e_1$ and $e_2$ act on $\mathfrak{g}/\mathfrak{h}$ as $B$ and $J$, or as $B$ and $N_1$, respectively. Then $\operatorname{ad}(e_1)$ is diagonalizable on $\mathfrak{g}$, with eigenvalues $\{-1,0,0,0,0,1\}$ in the first case and $\{-1,0,0,0,1,1\}$ in the second one. Moreover, in the first case $\operatorname{ad}(e_2)$ is diagonalizable over $\mathbb{C}$ on $\mathfrak{g}$, with eigenvalues $\{-i,0,0,0,0,i\}$.
\end{lemma}

\begin{proof}
Let $\pi\colon\mathfrak{g}\to\mathfrak{g}/\mathfrak{h}$ be the projection, let $\bar A_1$ and $\bar A_2$ be the endomorphisms of $\mathfrak{g}/\mathfrak{h}$ induced by $\operatorname{ad}(e_1)$ and $\operatorname{ad}(e_2)$, and let $\mathfrak{g}_0$ be the generalized eigenspace of $\operatorname{ad}(e_1)$ for the eigenvalue $0$.
As in the proof of Lemma~\ref{le: reductive}, $\pi(\mathfrak{g}_0)\subset\ker\bar A_1$, since $\bar A_1$ is diagonalizable, so $\operatorname{ad}(e_1)$ maps $\mathfrak{g}_0$ into $\mathfrak{g}_0\cap\mathfrak{h}$.
Moreover, since $\mathfrak{h}$ is $\operatorname{ad}(e_1)$-invariant, the eigenvalues of $\operatorname{ad}(e_1)$ are those of its restriction to $\mathfrak{h}$, namely $\{0,0\}$ in the first case and $\{0,1\}$ in the second one, together with those of $\bar A_1$, namely $\{-1,0,0,1\}$.

In the first case, $\mathfrak{h}\subset\mathfrak{g}_0$ and $\dim\mathfrak{g}_0=4$, so $\pi(\mathfrak{g}_0)=\ker\bar A_1$, on which $\bar A_2$ is invertible, as $J$ is a rotation on $\ker B=\spannew\{z_1,z_2\}$.
Therefore every $x\in\mathfrak{g}_0$ can be written as $x=[e_2,y]+z$ with $y\in\mathfrak{g}_0$ and $z\in\mathfrak{h}$, and, since $\mathfrak{h}$ is abelian and $[e_1,y]\in\mathfrak{h}$, the Jacobi identity gives $[e_1,x]=[e_2,[e_1,y]]=0$.
Hence $\operatorname{ad}(e_1)$ vanishes on $\mathfrak{g}_0$, and it is diagonalizable on $\mathfrak{g}$, since its non-zero eigenvalues are simple.
Since $B$ is invertible on $\ker J=\spannew\{\ell,n\}$, interchanging the roles of $e_1$ and $e_2$ the same argument shows that $\operatorname{ad}(e_2)$ is diagonalizable over $\mathbb{C}$ on $\mathfrak{g}$, with eigenvalues $\{-i,0,0,0,0,i\}$.

In the second case, $\mathfrak{g}_0\cap\mathfrak{h}=\spannew\{e_1\}$, and the eigenvalue $-1$ of $\operatorname{ad}(e_1)$ is simple. Let $u_3$ be a corresponding eigenvector, which does not belong to $\mathfrak{h}$.
If $\operatorname{ad}(e_1)$ does not vanish on $\mathfrak{g}_0$, then $[e_1,x]=e_1$ for some $x\in\mathfrak{g}_0$, and the Jacobi identity gives $(\operatorname{ad}(e_1)+\operatorname{Id})[x,u_3]=-u_3$, which is not possible, since $\ker(\operatorname{ad}(e_1)+\operatorname{Id})^2=\spannew\{u_3\}$.
Therefore $\operatorname{ad}(e_1)$ vanishes on $\mathfrak{g}_0$.
Finally, since $[e_1,e_2]=e_2$, the Jacobi identity shows that $u_2=[e_2,u_3]$ and $u_1=[e_2,u_2]$ satisfy $[e_1,u_2]=0$ and $[e_1,u_1]=u_1$.
Moreover, $\pi(u_3)$ spans the eigenspace of $\bar A_1$ for the eigenvalue $-1$, on which $\bar A_2^2$ does not vanish, as $N_1^2n=-\ell$, so $\pi(u_1)=\bar A_2^2\pi(u_3)\neq0$.
Thus $e_2$ and $u_1$ are linearly independent eigenvectors for the eigenvalue $1$, which has multiplicity $2$, and $\operatorname{ad}(e_1)$ is diagonalizable on $\mathfrak{g}$.
\end{proof}

\subsection{Boost (hyperbolic) isotropy}\label{se:boost}
Let $\mathfrak{h}=\spannew\{e_1\}$, where $e_1$ acts on $\mathfrak{g}/\mathfrak{h}$ as a boost. By Lemma~\ref{le: reductive}, $\operatorname{ad}(e_1)$ is diagonalizable on $\mathfrak{g}$, with eigenvalues $\{-1,0,0,0,1\}$.
Taking eigenvectors $u_1$ and $u_3$ for the eigenvalues $1$ and $-1$, and a basis $\{e_1,u_2,u_4\}$ of the eigenspace $\mathfrak{g}_0$ for the eigenvalue $0$, we get a basis $\{e_1,u_1,u_2,u_3,u_4\}$ of $\mathfrak{g}$ such that $\operatorname{ad}(e_1)$ is determined by
\begin{equation}\label{eq: boost isotropy}
[e_1,u_1]=u_1,
\quad
[e_1,u_3]=-u_3 .
\end{equation}

\begin{proposition}\label{pr: boost admissible}
Let $(\mathfrak{g},\mathfrak{h})$ be a pair whose isotropy acts on $\mathfrak{g}/\mathfrak{h}$ as a boost. Then there exists a subalgebra $\tilde{\mathfrak{m}}$ of $\mathfrak{g}$ such that $\mathfrak{g}=\mathfrak{h}\oplus\tilde{\mathfrak{m}}$.
\end{proposition}

\begin{proof}
Let $\mathfrak{g}_{-1}=\spannew\{u_3\}$ and $\mathfrak{g}_1=\spannew\{u_1\}$, so that $\mathfrak{g}=\mathfrak{g}_{-1}\oplus\mathfrak{g}_0\oplus\mathfrak{g}_1$ is the decomposition of $\mathfrak{g}$ into eigenspaces of $\operatorname{ad}(e_1)$.
Since $\operatorname{ad}(e_1)$ is a derivation of $\mathfrak{g}$, one has $[\mathfrak{g}_i,\mathfrak{g}_j]\subset\mathfrak{g}_{i+j}$ for $|i+j|\leq 1$, and hence $[u_1,u_2]$ and $[u_1,u_4]$ are multiples of $u_1$, $[u_2,u_3]$ and $[u_3,u_4]$ are multiples of $u_3$, and $[u_1,u_3]$ and $[u_2,u_4]$ belong to $\mathfrak{g}_0$.

Moreover, adding suitable multiples of $e_1$ to $u_2$ and $u_4$, which preserves~\eqref{eq: boost isotropy}, we may assume $[u_1,u_2]=[u_1,u_4]=0$.
Then the Jacobi identity gives $[u_1,[u_2,u_4]]=0$, so the $e_1$-component of $[u_2,u_4]\in\mathfrak{g}_0$ vanishes, and $\mathfrak{k}=\spannew\{u_2,u_4\}$ is a subalgebra of $\mathfrak{g}$.
Now, in order to construct $\tilde{\mathfrak{m}}$, we consider $w=[u_1,u_3]\in\mathfrak{g}_0$.

\subsubsection*{Case 1: $w\in\mathfrak{k}$}
In this case $\tilde{\mathfrak{m}}=\spannew\{u_1,u_2,u_3,u_4\}$ contains all the brackets $[u_i,u_j]$, so it is a subalgebra of $\mathfrak{g}$ with $\mathfrak{g}=\mathfrak{h}\oplus\tilde{\mathfrak{m}}$.

\subsubsection*{Case 2: $w\notin\mathfrak{k}$}
Replacing $u_3$ by a suitable multiple of itself, we may assume $w=e_1+v$ with $v\in\mathfrak{k}$.
Since $[\mathfrak{k},u_3]\subset\mathfrak{g}_{-1}$, there exists $\chi_3\in\mathfrak{k}^*$ such that $[x,u_3]=\chi_3(x)u_3$ for all $x\in\mathfrak{k}$. Then the Jacobi identity gives $[x,w]=[[x,u_1],u_3]+[u_1,[x,u_3]]=\chi_3(x)w$, while $[x,w]=[x,v]\in\mathfrak{k}$, as $x$ commutes with $e_1$.
Since $w\notin\mathfrak{k}$, it follows that $\chi_3=0$, i.e., $\mathfrak{k}$ centralizes $u_1$, $u_3$ and $w$.
Thus $[u_1,w]=[u_1,e_1]=-u_1$ and $[u_3,w]=[u_3,e_1]=u_3$, so $\spannew\{u_1,u_3,w\}$ is a subalgebra isomorphic to $\mathfrak{so}(2,1)$ which commutes with $\mathfrak{k}$.
It suffices to find a two-dimensional subalgebra of it which does not contain $w$, and $\spannew\{2u_1+u_3,w+u_3\}$ is one, since
\[
[2u_1+u_3,w+u_3]=2(w+u_3)-(2u_1+u_3) .
\]
This shows that $\tilde{\mathfrak{m}}=\spannew\{2u_1+u_3,w+u_3\}\oplus\mathfrak{k}$ is a four-dimensional subalgebra of $\mathfrak{g}$.
Finally, $e_1\notin\tilde{\mathfrak{m}}$, since otherwise $w=e_1+v\in\tilde{\mathfrak{m}}$, and comparing the $u_1$- and $u_3$-components one gets $w\in\mathfrak{k}$. Hence $\mathfrak{g}=\mathfrak{h}\oplus\tilde{\mathfrak{m}}$.
\end{proof}

\subsection{Loxodromic isotropy}\label{se:loxodromic}
Let $\mathfrak{h}=\spannew\{e_1\}$, where $e_1$ acts on $\mathfrak{g}/\mathfrak{h}$ as a loxodromic element, i.e., the endomorphism of $\mathfrak{g}/\mathfrak{h}$ induced by $\operatorname{ad}(e_1)$ is diagonalizable over $\mathbb{C}$ with eigenvalues $\{-1,-\mu i,\mu i,1\}$ for some $\mu>0$.
Then, by Lemma~\ref{le: reductive}, $\operatorname{ad}(e_1)$ is diagonalizable over $\mathbb{C}$ on $\mathfrak{g}$ with eigenvalues $\{-1,-\mu i,0,\mu i,1\}$.
Let $u_1$ and $u_3$ be eigenvectors for the eigenvalues $1$ and $-1$, let $u_2$ be a non-zero element of the kernel of $\operatorname{ad}(e_1)^2+\mu^2\operatorname{Id}$, and let $u_4=\mu^{-1}[e_1,u_2]$. Then $\{e_1,u_1,u_2,u_3,u_4\}$ is a basis of $\mathfrak{g}$ such that $\operatorname{ad}(e_1)$ is determined by
\begin{equation}\label{eq: loxodromic isotropy}
[e_1,u_1]=u_1,
\quad
[e_1,u_2]=\mu u_4,
\quad
[e_1,u_3]=-u_3,
\quad
[e_1,u_4]=-\mu u_2 .
\end{equation}

\begin{proposition}\label{pr: loxodromic admissible}
Let $(\mathfrak{g},\mathfrak{h})$ be a pair whose isotropy acts on $\mathfrak{g}/\mathfrak{h}$ as a loxodromic element. Then $\tilde{\mathfrak{m}}=\spannew\{u_1,u_2,u_3,u_4\}$, with $u_1,\dots,u_4$ as in~\eqref{eq: loxodromic isotropy}, is an abelian subalgebra of $\mathfrak{g}$.
\end{proposition}

\begin{proof}
Since $\operatorname{ad}(e_1)$ is a derivation of the complexification of $\mathfrak{g}$, the bracket of two eigenvectors of $\operatorname{ad}(e_1)$ with eigenvalues $\lambda_1$ and $\lambda_2$ is either zero or an eigenvector with eigenvalue $\lambda_1+\lambda_2$.
By~\eqref{eq: loxodromic isotropy}, $u_2+iu_4$ and $u_2-iu_4$ are eigenvectors with eigenvalues $-\mu i$ and $\mu i$. Since none of the complex numbers $\pm1\pm\mu i$ is an eigenvalue of $\operatorname{ad}(e_1)$, $u_1$ and $u_3$ commute with $u_2$ and $u_4$.
Moreover, $[u_1,u_3]$ and $[u_2,u_4]$ belong to $\ker\operatorname{ad}(e_1)=\spannew\{e_1\}$, so $[u_1,u_3]=\alpha e_1$ and $[u_2,u_4]=\beta e_1$ for some $\alpha,\beta\in\mathbb{R}$.
Then the Jacobi identity for the triples $(u_1,u_2,u_3)$ and $(u_1,u_2,u_4)$ gives $\alpha[u_2,e_1]=\beta[u_1,e_1]=0$, which shows that $\alpha=\beta=0$.
Therefore $\tilde{\mathfrak{m}}$ is an abelian subalgebra of $\mathfrak{g}$ with $\mathfrak{g}=\mathfrak{h}\oplus\tilde{\mathfrak{m}}$.
\end{proof}

\subsection{Boost and rotational isotropy}\label{se:BJ}
Let $\mathfrak{h}=\spannew\{e_1,e_2\}$, where $e_1$ and $e_2$ act on $\mathfrak{g}/\mathfrak{h}$ as $B$ and $J$, respectively, so that $\mathfrak{h}$ is abelian.
By Lemma~\ref{le: reductive two}, $\operatorname{ad}(e_1)$ and $\operatorname{ad}(e_2)$ are diagonalizable over $\mathbb{C}$ on $\mathfrak{g}$, and, since they commute, they are simultaneously diagonalizable. Their pairs of common eigenvalues are those on $\mathfrak{h}$, namely $(0,0)$ twice, together with those of the endomorphisms induced on $\mathfrak{g}/\mathfrak{h}$, namely $(1,0)$, $(-1,0)$, $(0,i)$ and $(0,-i)$, so the common eigenspace for $(0,0)$ is $\mathfrak{h}$ and the other four are one-dimensional.
The common eigenspaces for $(1,0)$ and $(-1,0)$ are spanned by real vectors $u_1$ and $u_3$, and, if $u_2-iu_4$, with $u_2,u_4\in\mathfrak{g}$, spans the common eigenspace for $(0,i)$, then $u_2+iu_4$ spans the one for $(0,-i)$. This gives a basis $\{e_1,e_2,u_1,u_2,u_3,u_4\}$ of $\mathfrak{g}$ such that $\operatorname{ad}(e_1)$ and $\operatorname{ad}(e_2)$ are determined by
\begin{equation}\label{eq: boost rotation isotropy}
[e_1,u_1]=u_1,
\quad
[e_1,u_3]=-u_3,
\quad
[e_2,u_2]=u_4,
\quad
[e_2,u_4]=-u_2 .
\end{equation}
In particular, the pair $(\mathfrak{g},\mathfrak{h})$ is reductive.

\begin{proposition}\label{pr: boost rotation admissible}
Let $(\mathfrak{g},\mathfrak{h})$ be a pair whose isotropy acts on $\mathfrak{g}/\mathfrak{h}$ as $\spannew\{B,J\}$. Then $\tilde{\mathfrak{m}}=\spannew\{u_1,u_2,u_3,u_4\}$, with $u_1,\dots,u_4$ as in~\eqref{eq: boost rotation isotropy}, is a symmetric complement of $\mathfrak{h}$ in $\mathfrak{g}$.
\end{proposition}

\begin{proof}
The bracket of two common eigenvectors of $\operatorname{ad}(e_1)$ and $\operatorname{ad}(e_2)$ with pairs of common eigenvalues $(\lambda_1,\lambda_2)$ and $(\lambda_1',\lambda_2')$ is either zero or a common eigenvector with the pair of common eigenvalues $(\lambda_1+\lambda_1',\lambda_2+\lambda_2')$.
By~\eqref{eq: boost rotation isotropy}, $u_1$, $u_3$, $u_2-iu_4$ and $u_2+iu_4$ are common eigenvectors with pairs of common eigenvalues $(1,0)$, $(-1,0)$, $(0,i)$ and $(0,-i)$. The sums of two of these pairs are $(\pm2,0)$, $(0,\pm2i)$, $(\pm1,\pm i)$ and $(0,0)$, and none of them, other than $(0,0)$, is a pair of common eigenvalues.
Thus $u_1$ and $u_3$ commute with $u_2$ and $u_4$, while $[u_1,u_3]$ and $[u_2,u_4]$ belong to the common eigenspace for $(0,0)$, which is $\mathfrak{h}$.
Therefore $\tilde{\mathfrak{m}}$ is a symmetric complement of $\mathfrak{h}$.
\end{proof}

\subsection{Boost and null rotational isotropy}\label{se:BN1}
Let $\mathfrak{h}=\spannew\{e_1,e_2\}$, where $e_1$ and $e_2$ act on $\mathfrak{g}/\mathfrak{h}$ as $B$ and $N_1$, respectively, so that $[e_1,e_2]=e_2$.
In a suitable basis $\{\bar u_1,\bar u_2,\bar u_3,\bar u_4\}$ of $\mathfrak{g}/\mathfrak{h}$, the endomorphisms induced by $\operatorname{ad}(e_1)$ and $\operatorname{ad}(e_2)$ are determined by $\bar u_1\mapsto\bar u_1$, $\bar u_3\mapsto-\bar u_3$ and by $\bar u_2\mapsto\bar u_1$, $\bar u_3\mapsto\bar u_2$, respectively.

By Lemma~\ref{le: reductive two}, $\operatorname{ad}(e_1)$ is diagonalizable on $\mathfrak{g}$, with eigenvalues $\{-1,0,0,0,1,1\}$. Let $u_3$ be an eigenvector for the eigenvalue $-1$ whose image in $\mathfrak{g}/\mathfrak{h}$ is $\bar u_3$, and let $u_2=[e_2,u_3]$ and $u_1=[e_2,u_2]$, whose images are $\bar u_2$ and $\bar u_1$.
As shown in the proof of Lemma~\ref{le: reductive two}, $[e_1,u_2]=0$ and $[e_1,u_1]=u_1$. Moreover, $[e_1,[e_2,u_1]]=2[e_2,u_1]$, so $[e_2,u_1]=0$, as $2$ is not an eigenvalue of $\operatorname{ad}(e_1)$.
Next, let $u_4\in\ker\operatorname{ad}(e_1)$ with image $\bar u_4$. Then $[e_1,[e_2,u_4]]=[e_2,u_4]$ and $[e_2,u_4]\in\mathfrak{h}$, so $[e_2,u_4]\in\spannew\{e_2\}$, and adding a suitable multiple of $e_1$ to $u_4$ we may assume $[e_2,u_4]=0$.
Thus we get a basis $\{e_1,e_2,u_1,u_2,u_3,u_4\}$ of $\mathfrak{g}$ such that $\operatorname{ad}(e_1)$ and $\operatorname{ad}(e_2)$ are determined by
\begin{equation}\label{eq: boost null isotropy}
[e_1,e_2]=e_2,
\quad
[e_1,u_1]=u_1,
\quad
[e_1,u_3]=-u_3,
\quad
[e_2,u_2]=u_1,
\quad
[e_2,u_3]=u_2 .
\end{equation}
In particular, the pair $(\mathfrak{g},\mathfrak{h})$ is reductive.

\begin{proposition}\label{pr: boost null admissible}
Let $(\mathfrak{g},\mathfrak{h})$ be a pair whose isotropy acts on $\mathfrak{g}/\mathfrak{h}$ as $\spannew\{B,N_1\}$. Then $\tilde{\mathfrak{m}}=\spannew\{u_1,u_2,u_3,u_4\}$, with $u_1,\dots,u_4$ as in~\eqref{eq: boost null isotropy}, is a subalgebra of $\mathfrak{g}$.
\end{proposition}

\begin{proof}
By~\eqref{eq: boost null isotropy}, the decomposition of $\mathfrak{g}$ into eigenspaces of $\operatorname{ad}(e_1)$ is $\mathfrak{g}=\mathfrak{g}_{-1}\oplus\mathfrak{g}_0\oplus\mathfrak{g}_1$, with $\mathfrak{g}_{-1}=\spannew\{u_3\}$, $\mathfrak{g}_0=\spannew\{e_1,u_2,u_4\}$ and $\mathfrak{g}_1=\spannew\{e_2,u_1\}$.
Since $[\mathfrak{g}_i,\mathfrak{g}_j]\subset\mathfrak{g}_{i+j}$ for $|i+j|\leq1$, one has $[u_2,u_3]=\alpha u_3$ and $[u_3,u_4]=\beta u_3$ for some $\alpha,\beta\in\mathbb{R}$.
Then, since $\operatorname{ad}(e_2)$ is also a derivation of $\mathfrak{g}$,~\eqref{eq: boost null isotropy} gives
\[
\begin{array}{ll}
[u_1,u_3]=[e_2,[u_2,u_3]]=\alpha u_2,
&
[u_1,u_2]=[e_2,[u_1,u_3]]=\alpha u_1,
\\
\noalign{\smallskip}
{[u_2,u_4]}=[e_2,[u_3,u_4]]=\beta u_2,
&
[u_1,u_4]=[e_2,[u_2,u_4]]=\beta u_1 .
\end{array}
\]
Therefore $\tilde{\mathfrak{m}}=\spannew\{u_1,u_2,u_3,u_4\}$ is a subalgebra of $\mathfrak{g}$ with $\mathfrak{g}=\mathfrak{h}\oplus\tilde{\mathfrak{m}}$.
\end{proof}

\section{Spatial rotation isotropy}\label{se:rotation}
Let $\mathfrak{h}=\spannew\{e_1\}$, where $e_1$ acts on $\mathfrak{g}/\mathfrak{h}$ as a spatial rotation, i.e., the endomorphism of $\mathfrak{g}/\mathfrak{h}$ induced by $\operatorname{ad}(e_1)$ is diagonalizable over $\mathbb{C}$ with eigenvalues $\{-i,0,0,i\}$.
Then, by Lemma~\ref{le: reductive}, $\operatorname{ad}(e_1)$ is diagonalizable over $\mathbb{C}$ on $\mathfrak{g}$ with eigenvalues $\{-i,0,0,0,i\}$.
Let $u_1$ be a non-zero element of the kernel of $\operatorname{ad}(e_1)^2+\operatorname{Id}$ and let $u_3=[e_1,u_1]$. Taking also a basis $\{e_1,u_2,u_4\}$ of the eigenspace $\mathfrak{g}_0$ for the eigenvalue $0$, we get a basis $\{e_1,u_1,u_2,u_3,u_4\}$ of $\mathfrak{g}$ such that $\operatorname{ad}(e_1)$ is determined by
\begin{equation}\label{eq: rotation isotropy}
[e_1,u_1]=u_3,
\quad
[e_1,u_3]=-u_1 .
\end{equation}

\begin{proposition}\label{pr: rotation admissible}
Let $(\mathfrak{g},\mathfrak{h})$ be a pair whose isotropy acts on $\mathfrak{g}/\mathfrak{h}$ as a spatial rotation, and which is not isomorphic to the pair with $\mathfrak{h}=\spannew\{e_1\}$ and $\mathfrak{g}$ determined in a basis $\{e_1,u_1,u_2,u_3,u_4\}$ by
\begin{equation}\label{eq: rotation exceptional}
[e_1,u_1]=u_3,
\quad
[e_1,u_3]=-u_1,
\quad
[u_1,u_3]=e_1,
\quad
[u_2,u_4]=u_2 .
\end{equation}
Then the pair $(\mathfrak{g},\mathfrak{h})$ is admissible.
\end{proposition}

\begin{proof}
For any $x\in\mathfrak{g}_0$, $\operatorname{ad}(x)$ commutes with $\operatorname{ad}(e_1)$, so it preserves $\mathfrak{g}_0$ and the kernel $\spannew\{u_1,u_3\}$ of $\operatorname{ad}(e_1)^2+\operatorname{Id}$.
Hence $[u_1,u_2]$ and $[u_1,u_4]$ are linear combinations of $u_1$ and $u_3$, and $[u_2,u_4]$ and $[u_1,u_3]$ belong to $\mathfrak{g}_0$, the latter since $[e_1,[u_1,u_3]]=[u_3,u_3]-[u_1,u_1]=0$.

Moreover, adding suitable multiples of $e_1$ to $u_2$ and $u_4$, which preserves~\eqref{eq: rotation isotropy}, we may assume that $[u_1,u_2]$ and $[u_1,u_4]$ are multiples of $u_1$.
Thus, setting $\mathfrak{k}=\spannew\{u_2,u_4\}$, there exists $\chi_1\in\mathfrak{k}^*$ such that $[x,u_1]=\chi_1(x)u_1$ for all $x\in\mathfrak{k}$, and then $[x,u_3]=[e_1,[x,u_1]]=\chi_1(x)u_3$.
Now the Jacobi identity gives $[u_1,[u_2,u_4]]=0$, so the $e_1$-component of $[u_2,u_4]\in\mathfrak{g}_0$ vanishes, and $\mathfrak{k}$ is a subalgebra of $\mathfrak{g}$.
In order to construct an admissible complement $\tilde{\mathfrak{m}}$ of $\mathfrak{h}$, we consider $w=[u_1,u_3]\in\mathfrak{g}_0$.

\subsubsection*{Case 1: $w\in\mathfrak{k}$}
In this case $\tilde{\mathfrak{m}}=\spannew\{u_1,u_2,u_3,u_4\}$ contains all the brackets $[u_i,u_j]$, so it is a subalgebra of $\mathfrak{g}$ with $\mathfrak{g}=\mathfrak{h}\oplus\tilde{\mathfrak{m}}$.

\subsubsection*{Case 2: $w\notin\mathfrak{k}$}
Replacing $u_1$ and $u_3$ by $\lambda u_1$ and $\lambda u_3$ for a suitable $\lambda>0$, which preserves~\eqref{eq: rotation isotropy} and replaces $w$ by $\lambda^2w$, we may assume $w=\ve e_1+v$ with $\ve^2=1$ and $v\in\mathfrak{k}$.
For any $x\in\mathfrak{k}$, the Jacobi identity gives $[x,w]=[[x,u_1],u_3]+[u_1,[x,u_3]]=2\chi_1(x)w$, while $[x,w]=[x,v]\in\mathfrak{k}$, as $x$ commutes with $e_1$.
Since $w\notin\mathfrak{k}$, it follows that $\chi_1=0$, i.e., $\mathfrak{k}$ centralizes $u_1$, $u_3$ and $w$.
Thus $[u_1,w]=\ve[u_1,e_1]=-\ve u_3$ and $[u_3,w]=\ve[u_3,e_1]=\ve u_1$, so $\spannew\{u_1,u_3,w\}$ is a subalgebra which commutes with $\mathfrak{k}$, isomorphic to $\mathfrak{so}(2,1)$ if $\ve=-1$ and to $\mathfrak{so}(3)$ if $\ve=1$.
Unlike $\mathfrak{so}(2,1)$, the algebra $\mathfrak{so}(3)$ has no two-dimensional subalgebras, so we analyze the cases $\ve=-1$, $\ve=1$ with $v\neq 0$, and $\ve=1$ with $v=0$ separately.

\subsubsection*{Case 2.1: $\ve=-1$}
In this case $[u_1,u_3+w]=w+u_3$, which shows that $\tilde{\mathfrak{m}}=\spannew\{u_1,u_3+w\}\oplus\mathfrak{k}$ is a four-dimensional subalgebra of $\mathfrak{g}$.
Moreover, the $e_1$-component of any element of $\tilde{\mathfrak{m}}$ is the opposite of its $u_3$-component, as $w=-e_1+v$, so $e_1\notin\tilde{\mathfrak{m}}$ and $\mathfrak{g}=\mathfrak{h}\oplus\tilde{\mathfrak{m}}$.

\subsubsection*{Case 2.2: $\ve=1$, $v\neq 0$}
In this case, replacing $u_2$ and $u_4$ by a suitable basis of $\mathfrak{k}$, we may assume $v=u_2$, i.e., $w=e_1+u_2$.
Then $\tilde{\mathfrak{m}}=\spannew\{u_1,u_3,w,u_4\}$ is a subalgebra of $\mathfrak{g}$, since $[u_1,u_3]=w$, $[u_1,w]=-u_3$, $[u_3,w]=u_1$ and $u_4$ centralizes $u_1$, $u_3$ and $w$.
Moreover, the $e_1$- and $u_2$-components of any element of $\tilde{\mathfrak{m}}$ coincide, so $e_1\notin\tilde{\mathfrak{m}}$ and $\mathfrak{g}=\mathfrak{h}\oplus\tilde{\mathfrak{m}}$.

\subsubsection*{Case 2.3: $\ve=1$, $v=0$}
In this case $w=e_1$, and the only brackets of $\mathfrak{g}$ which may be non-zero are $[e_1,u_1]=u_3$, $[e_1,u_3]=-u_1$, $[u_1,u_3]=e_1$ and $[u_2,u_4]$.
If $\mathfrak{k}$ is abelian, then $\tilde{\mathfrak{m}}=\spannew\{u_1,u_2,u_3,u_4\}$ is a symmetric complement of $\mathfrak{h}$.
Otherwise, replacing $u_2$ and $u_4$ by a suitable basis of $\mathfrak{k}$, we may assume $[u_2,u_4]=u_2$. Hence $(\mathfrak{g},\mathfrak{h})$ is isomorphic to the pair given by~\eqref{eq: rotation exceptional}, which is excluded by hypothesis.
\end{proof}

\begin{remark}\label{re:rotation exceptional}\rm
The pair given by~\eqref{eq: rotation exceptional}, which is not covered by Proposition~\ref{pr: rotation admissible}, is reductive, since $\mathfrak{m}=\spannew\{u_1,u_2,u_3,u_4\}$ is an $\operatorname{ad}(\mathfrak{h})$-invariant complement of $\mathfrak{h}$.
The $G$-invariant Lorentzian metrics are given by $g=a\,(u^1\circ u^1+u^3\circ u^3)+b\,u^2\circ u^2+2c\,u^2\circ u^4+d\,u^4\circ u^4$, with $a>0$ and $bd-c^2<0$. Moreover, $\mathfrak{g}$ is the direct sum of the ideals $\spannew\{e_1,u_1,u_3\}\cong\mathfrak{so}(3)$ and $\spannew\{u_2,u_4\}$, which are orthogonal with respect to $g$. Hence the corresponding homogeneous space is locally isometric to the product of a round sphere $\mathbb{S}^2$ and a two-dimensional Lie group with a left-invariant Lorentzian metric, which has constant sectional curvature, so it is locally symmetric (this is the pair $1.1^2(6)$ in Komrakov's list).
\end{remark}

\section{Null rotation isotropy}\label{se:null}
In this section the isotropy is generated by null rotations, i.e., it acts on $\mathfrak{g}/\mathfrak{h}$ as $\spannew\{N_1\}$ or as $\spannew\{N_1,N_2\}$. In both cases the isotropy acts nilpotently and fixes the null vector $\ell$, Lemmas~\ref{le: reductive} and~\ref{le: reductive two} do not apply, and non-reductive pairs occur. As we shall see, these isotropy algebras give rise to the plane waves and to the metrics $g_\kappa$ in the Main Theorem.

\subsection{One null rotation}\label{se:141}
Let $\mathfrak{h}=\spannew\{e_1\}$, where $e_1$ acts on $\mathfrak{g}/\mathfrak{h}$ as a null rotation, i.e., the endomorphism of $\mathfrak{g}/\mathfrak{h}$ induced by $\operatorname{ad}(e_1)$ is nilpotent, with Jordan blocks of sizes $3$ and $1$.
We consider reductive and non-reductive pairs separately, since the construction of an adapted basis is different in each case.

\subsubsection{Reductive pairs}\label{se:null-reductive}
If the pair $(\mathfrak{g},\mathfrak{h})$ is reductive, then $\mathfrak{h}$ has an $\operatorname{ad}(e_1)$-invariant complement $\mathfrak{m}$, on which $\operatorname{ad}(e_1)$ acts as on $\mathfrak{g}/\mathfrak{h}$.
Let $u_3\in\mathfrak{m}$ with $[e_1,[e_1,u_3]]\neq0$, let $u_2=[e_1,u_3]$ and $u_1=[e_1,u_2]$, and let $u_4\in\mathfrak{m}$ be such that $u_1$ and $u_4$ span the kernel of $\operatorname{ad}(e_1)$ on $\mathfrak{m}$. Then $\{e_1,u_1,u_2,u_3,u_4\}$ is a basis of $\mathfrak{g}$ such that $\operatorname{ad}(e_1)$ is determined by
\begin{equation}\label{eq: null isotropy}
[e_1,u_2]=u_1,
\quad
[e_1,u_3]=u_2 .
\end{equation}
The following lemma deals with the pairs which arise in Case~3 of the proof of Proposition~\ref{pr: null admissible}.

\begin{lemma}\label{re:Remark3.6}
Let $(\mathfrak{g},\mathfrak{h})$ be a pair with $\mathfrak{h}=\spannew\{e_1\}$ and $\mathfrak{g}$ determined in a basis $\{e_1,u_1,u_2,u_3,u_4\}$ by~\eqref{eq: null isotropy} and
\[
[u_1,u_3]=\eta_1u_1,
\quad
[u_2,u_3]=re_1+\eta_1u_2+\gamma_1u_4,
\quad
[u_3,u_4]=\gamma_3u_1+pu_4,
\]
the remaining brackets $[u_i,u_j]$ being zero, where $r,p,\eta_1,\gamma_1,\gamma_3\in\mathbb{R}$. Then the corresponding homogeneous spaces are plane waves.
\end{lemma}

\begin{proof}
The subspace $\mathfrak{m}=\spannew\{u_1,u_2,u_3,u_4\}$ is an $\operatorname{ad}(\mathfrak{h})$-invariant complement of $\mathfrak{h}$, and the $G$-invariant Lorentzian metrics are
$g=2a\,u^1\circ u^3-a\,u^2\circ u^2+b\,u^3\circ u^3+2c\,u^3\circ u^4+d\,u^4\circ u^4$, with $a<0<d$.
The changes of basis $u_3\mapsto u_3+su_1+tu_4$ and $(e_1,u_1,u_2,u_4)\mapsto(\mu e_1,\mu^2u_1,\mu u_2,\lambda u_4)$ preserve~\eqref{eq: null isotropy} and the form of the brackets above.
For suitable $s,t\in\mathbb{R}$ and $\mu,\lambda>0$, they give $a=-1$, $b=c=0$ and $d=1$, i.e., $g=-2u^1\circ u^3+u^2\circ u^2+u^4\circ u^4$.

A straightforward calculation using~\eqref{eq:Nomizu} shows that the non-zero values of the Nomizu map are
\[
\setlength{\arraycolsep}{3.5pt}
\begin{array}{lll}
\Lambda(u_2)u_2=\eta_1u_1,
&
\Lambda(u_3)u_1=-\eta_1u_1,
&
\Lambda(u_3)u_4=\gamma_3u_1+\tfrac12\gamma_1u_2,
\\ \noalign{\medskip}
\Lambda(u_2)u_3=\eta_1u_2+\tfrac12\gamma_1u_4,
&
\Lambda(u_3)u_2=-\tfrac12\gamma_1u_4,
&
\Lambda(u_4)u_3=\tfrac12\gamma_1u_2-pu_4,
\\ \noalign{\medskip}
\Lambda(u_2)u_4=\Lambda(u_4)u_2=\tfrac12\gamma_1u_1,
&
\Lambda(u_3)u_3=\eta_1u_3+\gamma_3u_4,
&
\Lambda(u_4)u_4=-pu_1 .
\end{array}
\]
Setting $\sigma=\eta_1+2p$ and $\delta=\frac14\gamma_1^2-p(\eta_1+p)$, it follows from~\eqref{eq:curv} that the non-zero components of the curvature tensor at the origin are
\[
\begin{array}{ll}
R(u_2,u_3)u_2=(r+\tfrac34\gamma_1^2)u_1,
&
R(u_3,u_4)u_2=\tfrac12\gamma_1\sigma u_1,
\\ \noalign{\medskip}
R(u_2,u_3)u_3=(r+\tfrac34\gamma_1^2)u_2-\tfrac12\gamma_1\sigma u_4,
&
R(u_3,u_4)u_3=\tfrac12\gamma_1\sigma u_2+\delta u_4,
\\ \noalign{\medskip}
R(u_2,u_3)u_4=-\tfrac12\gamma_1\sigma u_1,
&
R(u_3,u_4)u_4=\delta u_1 .
\end{array}
\]

Set $\ell_o=\spannew\{u_1\}$, a null line with $\ell_o^\perp=\spannew\{u_1,u_2,u_4\}$.
Since $[\mathfrak h,u_1]=0$ and, by the above expressions, $\Lambda(x)u_1\in\ell_o$ for all $x\in\mathfrak m$, $\ell_o$ extends to a parallel $G$-invariant null line field $\ell$ (Section~\ref{se:Nomizu}).
Moreover, $R(u_1,\cdot)=0$ and $R(u_2,u_4)=0$, which shows that $\ell_o^\perp$ is transversally flat (i.e., $R(\ell_o^\perp,\ell_o^\perp)=0$), and the only non-zero component of the Ricci operator is $\operatorname{Ric}(u_3)=\big(r+\frac12\gamma_1^2+p(\eta_1+p)\big)u_1$, so $\operatorname{Im}\operatorname{Ric}\subset\ell_o$.
Furthermore, a direct calculation with~\eqref{eq:nablaR} shows that $\nabla_{u_i}R=0$ for $i=1,2,4$.
Consequently, by $G$-invariance, $R(\ell^\perp,\ell^\perp)=0$, $\operatorname{Im}\operatorname{Ric}\subset\ell$ and $\nabla_{\ell^\perp}R=0$, so that $(M,g)$ is a plane wave.
\end{proof}


\begin{proposition}\label{pr: null admissible}
Let $(\mathfrak{g},\mathfrak{h})$ be a reductive pair whose isotropy acts on $\mathfrak{g}/\mathfrak{h}$ as a null rotation. Then either there exists a subalgebra $\tilde{\mathfrak{m}}$ of $\mathfrak{g}$ such that $\mathfrak{g}=\mathfrak{h}\oplus\tilde{\mathfrak{m}}$, or $(\mathfrak{g},\mathfrak{h})$ is isomorphic to one of the pairs in Lemma~\ref{re:Remark3.6}, whose homogeneous spaces are plane waves.
\end{proposition}

\begin{proof}
Since $\operatorname{ad}(e_1)$ is a derivation of $\mathfrak{g}$, by~\eqref{eq: null isotropy} one has
\[
\begin{array}{ll}
[e_1,[u_2,u_3]]=[u_1,u_3],
&
[e_1,[u_1,u_3]]=[u_1,u_2],
\\
\noalign{\smallskip}
{[e_1,[u_3,u_4]]}=[u_2,u_4],
&
[e_1,[u_2,u_4]]=[u_1,u_4],
\end{array}
\]
so all the brackets $[u_i,u_j]$ are determined by $[u_2,u_3]$ and $[u_3,u_4]$.
Moreover, adding suitable multiples of $e_1$ to $u_3$ and $u_4$, which preserves~\eqref{eq: null isotropy}, we may assume that the $u_1$-component of $[u_2,u_3]$ and the $u_2$-component of $[u_3,u_4]$ vanish.
Hence there exist $r,p,\eta_i,\gamma_i\in\mathbb{R}$ such that
\[
[u_2,u_3]=re_1+\eta_1u_2+\eta_2u_3+\gamma_1u_4,
\quad
[u_3,u_4]=\gamma_2e_1+\gamma_3u_1+\eta_3u_3+pu_4,
\]
and then the identities above give
\[
[u_1,u_2]=\eta_2u_1,
\quad
[u_1,u_3]=\eta_1u_1+\eta_2u_2,
\quad
[u_1,u_4]=\eta_3u_1,
\quad
[u_2,u_4]=\eta_3u_2 .
\]

Now the Jacobi identity holds by construction for the triples containing $e_1$, while for the triples $(u_1,u_2,u_3)$, $(u_1,u_2,u_4)$, $(u_1,u_3,u_4)$ and $(u_2,u_3,u_4)$ it gives
\[
\begin{array}{l}
\eta_3\gamma_1+2\eta_1\eta_2=\eta_2\eta_3=(\eta_1+p)\eta_3=p\eta_2-2\eta_3\gamma_1
\\
\noalign{\medskip}
\phantom{\eta_3\gamma_1+2\eta_1\eta_2}
=\eta_2\gamma_2-2\eta_3r=\gamma_2+2\eta_2\gamma_3=0 .
\end{array}
\]
We analyze the cases $\eta_2\neq0$, $\eta_2=0\neq\eta_3$ and $\eta_2=\eta_3=0$ separately.

\subsubsection*{Case 1: $\eta_2\neq 0$}
In this case the equations above give $\eta_3=\eta_1=p=\gamma_2=\gamma_3=0$, so the only non-zero brackets $[u_i,u_j]$ are $[u_1,u_2]=\eta_2u_1$, $[u_1,u_3]=\eta_2u_2$ and $[u_2,u_3]=re_1+\eta_2u_3+\gamma_1u_4$.
Hence $[u_1,\eta_2u_3+re_1]=\eta_2^2u_2$ and $[u_2,\eta_2u_3+re_1]=\eta_2(\eta_2u_3+re_1)+\eta_2\gamma_1u_4-ru_1$, while $\eta_2u_3+re_1$ commutes with $u_4$, so $\tilde{\mathfrak{m}}=\spannew\{u_1,u_2,\eta_2u_3+re_1,u_4\}$ is a subalgebra of $\mathfrak{g}$ with $\mathfrak{g}=\mathfrak{h}\oplus\tilde{\mathfrak{m}}$.

\subsubsection*{Case 2: $\eta_2=0$, $\eta_3\neq 0$}
In this case the equations above give $\gamma_1=r=\gamma_2=0$, so all the brackets $[u_i,u_j]$ belong to $\tilde{\mathfrak{m}}=\spannew\{u_1,u_2,u_3,u_4\}$, which is therefore a subalgebra of $\mathfrak{g}$ with $\mathfrak{g}=\mathfrak{h}\oplus\tilde{\mathfrak{m}}$.

\subsubsection*{Case 3: $\eta_2=\eta_3=0$}
In this case the equations above give $\gamma_2=0$, so the only non-zero brackets $[u_i,u_j]$ are those in Lemma~\ref{re:Remark3.6}, and the corresponding homogeneous spaces are plane waves.
\end{proof}

\subsubsection{Non-reductive pairs}\label{se:null-non-reductive}
If the pair $(\mathfrak{g},\mathfrak{h})$ is non-reductive, let $u_3\in\mathfrak{g}$ be an element whose image in $\mathfrak{g}/\mathfrak{h}$ does not belong to the kernel of the square of the endomorphism induced by $\operatorname{ad}(e_1)$, and let $u_2=[e_1,u_3]$ and $u_1=[e_1,u_2]$. Let also $u_4\in\mathfrak{g}$ be such that the images of $u_1$ and $u_4$ span the kernel of this endomorphism.
Then $\{e_1,u_1,u_2,u_3,u_4\}$ is a basis of $\mathfrak{g}$ with $[e_1,u_1]=\beta e_1$ for some $\beta\in\mathbb{R}$ and $[e_1,u_4]\in\mathfrak{h}$, so that $\operatorname{ad}(e_1)^4=0$.
Since $\operatorname{ad}(e_1)$ is a derivation of $\mathfrak{g}$, one has
\[
[e_1,[u_2,u_3]]=[u_1,u_3],
\qquad
[e_1,[u_1,u_3]]=\beta u_2+[u_1,u_2],
\qquad
[e_1,[u_1,u_2]]=\beta u_1 .
\]
Hence $\operatorname{ad}(e_1)^4[u_2,u_3]=2\beta^2e_1$, and it follows that $\beta=0$.
Moreover, $[e_1,u_4]\neq0$, since otherwise $\spannew\{u_1,u_2,u_3,u_4\}$ would be an $\operatorname{ad}(e_1)$-invariant complement of $\mathfrak{h}$. Hence, replacing $u_4$ by a suitable multiple of itself, we get a basis $\{e_1,u_1,u_2,u_3,u_4\}$ of $\mathfrak{g}$ such that $\operatorname{ad}(e_1)$ is determined by
\begin{equation}\label{eq: null isotropy non-reductive}
[e_1,u_2]=u_1,
\quad
[e_1,u_3]=u_2 ,
\quad
[e_1,u_4]=e_1.
\end{equation}
In particular, unlike in the reductive case, the Jordan blocks of $\operatorname{ad}(e_1)$ on $\mathfrak{g}$ have sizes $3$ and $2$.

\begin{proposition}\label{pr: null admissible non-reductive}
Let $(\mathfrak{g},\mathfrak{h})$ be a non-reductive pair whose isotropy acts on $\mathfrak{g}/\mathfrak{h}$ as a null rotation, and which is not isomorphic to the pair with $\mathfrak{h}=\spannew\{e_1\}$ and $\mathfrak{g}$ determined in a basis $\{e_1,u_1,u_2,u_3,u_4\}$ by~\eqref{eq: null isotropy non-reductive} and
\begin{equation}\label{eq: null non-reductive}
[u_1,u_4]=2u_1,
\quad
[u_2,u_3]=-e_1,
\quad
[u_2,u_4]=u_2 .
\end{equation}
Then there exists a subalgebra $\tilde{\mathfrak{m}}$ of $\mathfrak{g}$ such that $\mathfrak{g}=\mathfrak{h}\oplus\tilde{\mathfrak{m}}$.
\end{proposition}

\begin{proof}
As in the proof of Proposition~\ref{pr: null admissible}, one has
\[
\begin{array}{ll}
[e_1,[u_2,u_3]]=[u_1,u_3],
&
[e_1,[u_1,u_3]]=[u_1,u_2],
\\
\noalign{\smallskip}
{[e_1,[u_3,u_4]]}=[u_2,u_4]-u_2,
&
[e_1,[u_2,u_4]]=[u_1,u_4]-u_1,
\end{array}
\]
and adding suitable multiples of $e_1$ to $u_3$ and $u_4$, which preserves the brackets of $e_1$, we may assume that the $u_1$-component of $[u_2,u_3]$ and the $u_2$-component of $[u_3,u_4]$ vanish.
Hence there exist $r,p,\eta_i,\gamma_i\in\mathbb{R}$ such that
\[
[u_2,u_3]=re_1+\eta_1u_2+\eta_2u_3+\gamma_1u_4,
\quad
[u_3,u_4]=\gamma_2e_1+\gamma_3u_1+(\eta_3-1)u_3+pu_4,
\]
and then the identities above give
\[
\begin{array}{ll}
[u_1,u_2]=\eta_2u_1,
&
[u_1,u_3]=\gamma_1e_1+\eta_1u_1+\eta_2u_2,
\\
\noalign{\smallskip}
{[u_1,u_4]}=(\eta_3+1)u_1,
&
[u_2,u_4]=pe_1+\eta_3u_2 .
\end{array}
\]

Now the Jacobi identity holds by construction for the triples containing $e_1$, while for the triples $(u_1,u_2,u_3)$, $(u_1,u_2,u_4)$, $(u_1,u_3,u_4)$ and $(u_2,u_3,u_4)$ it gives
\[
\begin{array}{l}
(2+\eta_3)\gamma_1+2\eta_1\eta_2=\eta_2\eta_3=\eta_1-p-(\eta_1+p)\eta_3=(1-2\eta_3)\gamma_1+p\eta_2
\\
\noalign{\medskip}
\phantom{(2+\eta_3)\gamma_1+2\eta_1\eta_2}
=p(\eta_1-p)+2r(1-\eta_3)+\eta_2\gamma_2=\gamma_2+2\eta_2\gamma_3=0 .
\end{array}
\]
We analyze the cases $\eta_2\neq0$ and $\eta_2=0$ separately.

\subsubsection*{Case 1: $\eta_2\neq 0$}
In this case the equations above give $\eta_3=0$, $p=\eta_1$, $\gamma_1=-\eta_1\eta_2$, $\gamma_2=-2\eta_2\gamma_3$ and $r=\eta_2^2\gamma_3$, and a direct computation shows that $\tilde{\mathfrak{m}}=\spannew\{u_1,u_2-\eta_1e_1,\eta_2u_3+re_1,u_4\}$ is a subalgebra of $\mathfrak{g}$ with $\mathfrak{g}=\mathfrak{h}\oplus\tilde{\mathfrak{m}}$.

\subsubsection*{Case 2: $\eta_2=0$}
In this case the equations above give $\gamma_1=\gamma_2=0$, as $\eta_3$ cannot be both $-2$ and $\frac{1}{2}$, so the only non-zero brackets $[u_i,u_j]$ are $[u_1,u_3]=\eta_1u_1$, $[u_1,u_4]=(\eta_3+1)u_1$, $[u_2,u_3]=re_1+\eta_1u_2$, $[u_2,u_4]=pe_1+\eta_3u_2$ and $[u_3,u_4]=\gamma_3u_1+(\eta_3-1)u_3+pu_4$.
Hence, for any $\alpha\in\mathbb{R}$ one has
\[
\begin{array}{l}
[u_2+\alpha e_1,u_3]=(\eta_1+\alpha)(u_2+\alpha e_1)+(r-\alpha^2-\eta_1\alpha)e_1,
\\
\noalign{\smallskip}
{[u_2+\alpha e_1,u_4]}=\eta_3(u_2+\alpha e_1)+(p+\alpha-\alpha\eta_3)e_1,
\end{array}
\]
so $\tilde{\mathfrak{m}}=\spannew\{u_1,u_2+\alpha e_1,u_3,u_4\}$ is a subalgebra of $\mathfrak{g}$ with $\mathfrak{g}=\mathfrak{h}\oplus\tilde{\mathfrak{m}}$ if $\alpha^2+\eta_1\alpha=r$ and $p+\alpha-\alpha\eta_3=0$.
If $\eta_3\neq1$, then $\alpha=p(\eta_3-1)^{-1}$ satisfies the second condition, and the first one follows from the equations above, which give $\eta_1(1-\eta_3)=p(1+\eta_3)$ and $2r(1-\eta_3)=-p(\eta_1-p)$.
If $\eta_3=1$, then the equations above give $p=0$, so the second condition holds for any $\alpha$, and an $\alpha$ satisfying the first one exists if $\eta_1^2+4r\geq0$.

Finally, if $\eta_3=1$ and $\eta_1^2+4r<0$, we replace $u_3$ by $u_3-\frac{1}{2}\eta_1u_4-\frac{1}{2}\gamma_3u_1$. This also replaces $u_2=[e_1,u_3]$ by $u_2-\frac{1}{2}\eta_1e_1$, and it preserves the brackets of $e_1$. In the new basis, the only non-zero brackets $[u_i,u_j]$ are
\[
[u_1,u_4]=2u_1,
\qquad
[u_2,u_3]=(r+\tfrac{1}{4}\eta_1^2)e_1,
\qquad
[u_2,u_4]=u_2 .
\]
Since $r+\frac{1}{4}\eta_1^2<0$, replacing $u_1$, $u_2$, $u_3$ by $\lambda u_1$, $\lambda u_2$, $\lambda u_3$ for a suitable $\lambda>0$, we may assume $r+\frac{1}{4}\eta_1^2=-1$. Hence $(\mathfrak{g},\mathfrak{h})$ is isomorphic to the pair given by~\eqref{eq: null isotropy non-reductive} and~\eqref{eq: null non-reductive}, which is excluded by hypothesis.
\end{proof}

The non-reductive pair given by~\eqref{eq: null isotropy non-reductive} and~\eqref{eq: null non-reductive}, which is not covered by Proposition~\ref{pr: null admissible non-reductive}, gives rise to the metrics $g_\kappa$, and it is studied in Section~\ref{se:gkappa}.

\subsection{Two null rotations}\label{se:N1N2}
Let $\mathfrak{h}=\spannew\{e_1,e_2\}$, where $e_1$ and $e_2$ act on $\mathfrak{g}/\mathfrak{h}$ as $N_1$ and $N_2$, respectively, so that $\mathfrak{h}$ is abelian.
In a suitable basis $\{\bar u_1,\bar u_2,\bar u_3,\bar u_4\}$ of $\mathfrak{g}/\mathfrak{h}$, the endomorphisms induced by $\operatorname{ad}(e_1)$ and $\operatorname{ad}(e_2)$ are determined by $\bar u_2\mapsto\bar u_1$, $\bar u_3\mapsto-\bar u_2$ and by $\bar u_3\mapsto\bar u_4$, $\bar u_4\mapsto-\bar u_1$, respectively.
As in Section~\ref{se:141}, we consider reductive and non-reductive pairs separately.

\subsubsection{Reductive pairs}\label{se:N1N2-reductive}
If the pair $(\mathfrak{g},\mathfrak{h})$ is reductive, then $\mathfrak{h}$ has an $\operatorname{ad}(\mathfrak{h})$-invariant complement $\mathfrak{m}$, on which $\operatorname{ad}(e_1)$ and $\operatorname{ad}(e_2)$ act as on $\mathfrak{g}/\mathfrak{h}$.
Taking the basis $\{u_1,u_2,u_3,u_4\}$ of $\mathfrak{m}$ whose images in $\mathfrak{g}/\mathfrak{h}$ are $\bar u_1$, $\bar u_2$, $\bar u_3$ and $\bar u_4$, we get a basis $\{e_1,e_2,u_1,u_2,u_3,u_4\}$ of $\mathfrak{g}$ such that $\operatorname{ad}(e_1)$ and $\operatorname{ad}(e_2)$ are determined by
\begin{equation}\label{eq: two null isotropy}
[e_1,u_2]=u_1,
\quad
[e_1,u_3]=-u_2,
\quad
[e_2,u_3]=u_4,
\quad
[e_2,u_4]=-u_1 .
\end{equation}

\begin{proposition}\label{pr: two null admissible}
Let $(\mathfrak{g},\mathfrak{h})$ be a reductive pair whose isotropy acts on $\mathfrak{g}/\mathfrak{h}$ as $\spannew\{N_1,N_2\}$. Then the corresponding homogeneous spaces are plane waves.
\end{proposition}

\begin{proof}
Since $\operatorname{ad}(e_1)$ and $\operatorname{ad}(e_2)$ are derivations of $\mathfrak{g}$, by~\eqref{eq: two null isotropy} one has
\[
\begin{array}{ll}
[e_1,[u_2,u_3]]=[e_2,[u_3,u_4]]=[u_1,u_3],
&
[e_2,[u_2,u_3]]=-[e_1,[u_3,u_4]]=[u_2,u_4],
\\
\noalign{\smallskip}
{[e_1,[u_1,u_3]]}=-[u_1,u_2],
&
[e_2,[u_1,u_3]]=[u_1,u_4] .
\end{array}
\]
Let $\xi_i$ and $\zeta_i$ be the $u_i$-components of $[u_2,u_3]$ and $[u_3,u_4]$, respectively. Since $\operatorname{ad}(e_1)$ and $\operatorname{ad}(e_2)$ vanish on $\mathfrak{h}$, the first identity reads $\xi_2u_1-\xi_3u_2=\zeta_3u_4-\zeta_4u_1$, so $\xi_3=\zeta_3=0$ and $[u_1,u_3]=\eta_1u_1$, with $\eta_1=\xi_2=-\zeta_4$. Similarly, the second identity gives $[u_2,u_4]=-\eta_2u_1$, with $\eta_2=\xi_4=\zeta_2$, and the last two identities give $[u_1,u_2]=[u_1,u_4]=0$.

Moreover, adding suitable multiples of $e_1$ and $e_2$ to $u_3$, which preserves~\eqref{eq: two null isotropy}, we may assume that the $u_1$-components of $[u_2,u_3]$ and $[u_3,u_4]$ vanish.
Hence there exist $\gamma_1,\gamma_2,\gamma_3,\gamma_4\in\mathbb{R}$ such that
\[
[u_2,u_3]=\gamma_1e_1+\gamma_2e_2+\eta_1u_2+\eta_2u_4,
\quad
[u_3,u_4]=\gamma_4e_1+\gamma_3e_2+\eta_2u_2-\eta_1u_4 ,
\]
and the $u_1$-component of the Jacobi identity for the triple $(u_2,u_3,u_4)$ gives $\gamma_4=\gamma_2+\eta_1\eta_2$.
If we replace $e_1$, $e_2$, $u_2$, $u_4$ by $\cos\theta\,e_1+\sin\theta\,e_2$, $-\sin\theta\,e_1+\cos\theta\,e_2$, $\cos\theta\,u_2-\sin\theta\,u_4$, $\sin\theta\,u_2+\cos\theta\,u_4$, which preserves~\eqref{eq: two null isotropy} and the form of these brackets, then $\eta_1$ and $\eta_2$ do not change, while $\gamma_2+\frac{1}{2}\eta_1\eta_2$ is replaced by $(\gamma_2+\frac{1}{2}\eta_1\eta_2)\cos2\theta+\frac{1}{2}(\gamma_3-\gamma_1)\sin2\theta$.
Hence, for a suitable $\theta$, we may assume $\gamma_2=-\frac{1}{2}\eta_1\eta_2$. Therefore the only non-zero brackets of $\mathfrak{g}$ are
\[
\begin{array}{lll}
[e_1,u_2]=u_1,
&
[e_1,u_3]=-u_2,
&
[u_2,u_3]=\gamma_1e_1-\tfrac12\eta_1\eta_2e_2+\eta_1u_2+\eta_2u_4,
\\ \noalign{\smallskip}
{[e_2,u_3]}=u_4,
&
[e_2,u_4]=-u_1,
&
[u_3,u_4]=\tfrac12\eta_1\eta_2e_1+\gamma_3e_2+\eta_2u_2-\eta_1u_4,
\\ \noalign{\smallskip}
{[u_1,u_3]}=\eta_1u_1,
&
[u_2,u_4]=-\eta_2u_1 ,
&
\end{array}
\]
with $\eta_1,\eta_2,\gamma_1,\gamma_3\in\mathbb{R}$.
The subspace $\mathfrak{m}=\spannew\{u_1,u_2,u_3,u_4\}$ is an $\operatorname{ad}(\mathfrak{h})$-invariant complement of $\mathfrak{h}$, and the $G$-invariant Lorentzian metrics are
$g=2a\,u^1\circ u^3+a\,(u^2\circ u^2+u^4\circ u^4)+b\,u^3\circ u^3$, with $a>0$.

A straightforward calculation using~\eqref{eq:Nomizu} shows that the non-zero values of the Nomizu map are
\[
\begin{array}{lll}
\Lambda(u_2)u_3=\eta_1u_2+\tfrac12\eta_2u_4,
&
\Lambda(u_2)u_4=-\tfrac12\eta_2u_1,
&
\Lambda(u_3)u_2=-\tfrac12\eta_2u_4,
\\ \noalign{\medskip}
\Lambda(u_4)u_3=-\tfrac12\eta_2u_2+\eta_1u_4,
&
\Lambda(u_4)u_2=\tfrac12\eta_2u_1,
&
\Lambda(u_3)u_4=\tfrac12\eta_2u_2,
\\ \noalign{\medskip}
\Lambda(u_3)u_3=-\tfrac{b}{a}\eta_1u_1+\eta_1u_3,
&
\multicolumn{2}{l}{\Lambda(u_2)u_2=\Lambda(u_4)u_4=\Lambda(u_3)u_1=-\eta_1u_1 ,}
\end{array}
\]
and it follows from~\eqref{eq:curv} that the non-zero components of the curvature tensor at the origin are
\[
\begin{array}{ll}
R(u_2,u_3)u_2=(\gamma_1+\tfrac14\eta_2^2)u_1,
&
R(u_2,u_3)u_3=-(\gamma_1+\tfrac14\eta_2^2)u_2,
\\ \noalign{\medskip}
R(u_3,u_4)u_3=(\gamma_3+\tfrac14\eta_2^2)u_4,
&
R(u_3,u_4)u_4=-(\gamma_3+\tfrac14\eta_2^2)u_1 .
\end{array}
\]

Set $\ell_o=\spannew\{u_1\}$, a null line with $\ell_o^\perp=\spannew\{u_1,u_2,u_4\}$.
Since $[\mathfrak{h},u_1]=0$ and, by the above expressions, $\Lambda(x)u_1\in\ell_o$ for all $x\in\mathfrak m$, $\ell_o$ extends to a parallel $G$-invariant null line field $\ell$ (Section~\ref{se:Nomizu}).
Moreover, $R(u_1,\cdot)=0$ and $R(u_2,u_4)=0$, which shows that $\ell_o^\perp$ is transversally flat (i.e., $R(\ell_o^\perp,\ell_o^\perp)=0$), and the only non-zero component of the Ricci operator is $\operatorname{Ric}(u_3)=\tfrac{2\gamma_1+2\gamma_3+\eta_2^2}{2a}u_1$, so $\operatorname{Im}\operatorname{Ric}\subset\ell_o$.
Furthermore, a direct calculation with~\eqref{eq:nablaR} shows that $\nabla_{u_i}R=0$ for $i=1,2,4$, so that $(M,g)$ is a plane wave.
\end{proof}


\subsubsection{Non-reductive pairs}\label{se:N1N2-non-reductive}
If the pair $(\mathfrak{g},\mathfrak{h})$ is non-reductive, let $u_3\in\mathfrak{g}$ be an element whose image in $\mathfrak{g}/\mathfrak{h}$ is $\bar u_3$, and let $u_2=-[e_1,u_3]$, $u_1=[e_1,u_2]$ and $u_4=[e_2,u_3]$, whose images are $\bar u_2$, $\bar u_1$ and $\bar u_4$.
Then $\{e_1,e_2,u_1,u_2,u_3,u_4\}$ is a basis of $\mathfrak{g}$, and $[e_1,u_4]$, $[e_2,u_2]$ and $[e_2,u_4]+u_1$ belong to $\mathfrak{h}$.
Since $\mathfrak{h}$ is abelian, $\operatorname{ad}(e_1)$ and $\operatorname{ad}(e_2)$ commute and vanish on $\mathfrak{h}$, so
\[
[e_2,u_2]=-[e_2,[e_1,u_3]]=-[e_1,u_4],
\quad
[e_2,u_1]=[e_2,[e_1,u_2]]=[e_1,[e_2,u_2]]=0,
\]
and $[e_1,u_1]=-[e_1,[e_2,u_4]]=-[e_2,[e_1,u_4]]=0$.
Hence, setting $w=[e_2,u_2]=-[e_1,u_4]$ and $v=[e_2,u_4]+u_1$, and writing $w=w_1e_1+w_2e_2$ and $v=v_1e_1+v_2e_2$, the endomorphisms $\operatorname{ad}(e_1)$ and $\operatorname{ad}(e_2)$ are determined by
\begin{equation}\label{eq: two null isotropy non-reductive}
\begin{array}{l@{\quad}l@{\quad}l}
[e_1,u_2]=u_1,
&
[e_1,u_3]=-u_2,
&
[e_1,u_4]=-w,
\\
\noalign{\smallskip}
{[e_2,u_2]}=w,
&
[e_2,u_3]=u_4,
&
[e_2,u_4]=-u_1+v.
\end{array}
\end{equation}
Moreover, $w$ and $v$ do not both vanish, since otherwise $\spannew\{u_1,u_2,u_3,u_4\}$ would be an $\operatorname{ad}(\mathfrak{h})$-invariant complement of $\mathfrak{h}$.

\begin{proposition}\label{pr: two null admissible non-reductive}
Let $(\mathfrak{g},\mathfrak{h})$ be a non-reductive pair whose isotropy acts on $\mathfrak{g}/\mathfrak{h}$ as $\spannew\{N_1,N_2\}$. Then there exists a subalgebra $\tilde{\mathfrak{m}}$ of $\mathfrak{g}$ such that $\mathfrak{g}=\mathfrak{h}\oplus\tilde{\mathfrak{m}}$.
\end{proposition}

\begin{proof}
Since $\operatorname{ad}(e_1)$ and $\operatorname{ad}(e_2)$ are derivations of $\mathfrak{g}$, by~\eqref{eq: two null isotropy non-reductive} one has
\[
\begin{array}{l}
[u_1,u_3]=[e_1,[u_2,u_3]]=[e_2,[u_3,u_4]]-v_1u_2+v_2u_4,
\\
\noalign{\smallskip}
{[u_2,u_4]}=[e_2,[u_2,u_3]]+w_1u_2-w_2u_4=-[e_1,[u_3,u_4]]-w_1u_2+w_2u_4 .
\end{array}
\]
Write $[u_2,u_3]\equiv\alpha_2u_2+\alpha_3u_3+\alpha_4u_4$ and $[u_3,u_4]\equiv\beta_2u_2+\beta_3u_3+\beta_4u_4$ modulo $\spannew\{e_1,e_2,u_1\}$, on which $\operatorname{ad}(e_1)$ and $\operatorname{ad}(e_2)$ vanish.
We substitute these expressions in the identities above and use~\eqref{eq: two null isotropy non-reductive}.
The $u_2$- and $u_4$-components, the $u_1$-components and the $\mathfrak{h}$-components then give, respectively,
\[
\begin{array}{ll}
\alpha_3=v_1=2w_2,
&
\beta_3=-v_2=2w_1,
\\ \noalign{\smallskip}
\alpha_2=-\beta_4,
&
\alpha_4=\beta_2,
\\ \noalign{\smallskip}
2\alpha_4w+\beta_4v=0,
&
\alpha_4v-2\beta_4w=0 .
\end{array}
\]
If $w=0$, then $v=0$, which is not possible.
Hence $w\neq0$, so $w$ and $v=2w_2e_1-2w_1e_2$ are linearly independent, which shows that $\alpha_2=\alpha_4=\beta_2=\beta_4=0$.

Moreover, we replace $e_1$ and $e_2$ by $e_1'=\cos\theta\,e_1+\sin\theta\,e_2$ and $e_2'=-\sin\theta\,e_1+\cos\theta\,e_2$, which act on $\mathfrak{g}/\mathfrak{h}$ as $N_1$ and $N_2$ in the basis $\{\bar u_1,\allowbreak\cos\theta\,\bar u_2-\sin\theta\,\bar u_4,\allowbreak\bar u_3,\allowbreak\sin\theta\,\bar u_2+\cos\theta\,\bar u_4\}$. Constructing the new basis from $u_3$ as above, $w$ is replaced by
\[
\cos2\theta\,w-\tfrac{1}{2}\sin2\theta\,v=(w_1\cos\theta-w_2\sin\theta)e_1'+(w_1\sin\theta+w_2\cos\theta)e_2' ,
\]
so we may assume $w_2=0$, and hence $w_1\neq0$.

Then $\alpha_3=0$ and $\beta_3=2w_1$, so $[u_1,u_3]=0$ by the first identity above, and hence $[u_1,u_2]=-[e_1,[u_1,u_3]]=0$ and $[u_1,u_4]=[e_2,[u_1,u_3]]=0$, while $[u_2,u_4]=w_1u_2$ by the second identity above.
Furthermore, adding suitable multiples of $e_1$ and $e_2$ to $u_3$, which does not change $u_1$, $u_2$ and $u_4$, we may assume that the $u_1$- and $e_1$-components of $[u_2,u_3]$ vanish.
Finally, writing $[u_2,u_3]=\mu e_2$ and $[u_3,u_4]=\mu_1e_1+\mu_2e_2+\mu_0u_1+2w_1u_3$, the $e_1$-, $e_2$- and $u_1$-components of the Jacobi identity for the triple $(u_2,u_3,u_4)$ give $w_1\mu_2=0$, $5w_1\mu=0$ and $\mu=\mu_1$. Hence $[u_2,u_3]=0$ and $[u_3,u_4]\in\spannew\{u_1,u_3\}$, so $\tilde{\mathfrak{m}}=\spannew\{u_1,u_2,u_3,u_4\}$ is a subalgebra of $\mathfrak{g}$ with $\mathfrak{g}=\mathfrak{h}\oplus\tilde{\mathfrak{m}}$.
\end{proof}

\section{Homogeneous plane waves and Lie groups}\label{se:ondas-planas-gl}
Recall the definitions of pp-waves and plane waves from Section~\ref{se:Nomizu}. By a result of Brinkmann~\cite{Bri} (see also~\cite[Lemma~6.2]{Leistner}), a four-dimensional pp-wave admits local coordinates $(x^+,x^-,x^1,x^2)$ where the expression of the metric tensor becomes
\[
g=2\,dx^+\circ dx^-+H(x^+,x^1,x^2)\,dx^+\circ dx^++dx^1\circ dx^1+dx^2\circ dx^2 ,
\]
for some function $H(x^+,x^1,x^2)$. In the plane wave case, these coordinates can be specialized so that the function $H$ is quadratic, $H(x^+,x^1,x^2)=\vec{x}^TA(x^+)\vec{x}$, where $\vec{x}=(x^1,x^2)$ and $A=(a_{ij}(x^+))$ is a symmetric matrix (see~\cite[Section~8]{Leistner}).

By the work of Blau and O'{}Loughlin~\cite[Section~2.4]{BO03} (see also~\cite{HMZ} and~\cite{GL}), a homogeneous plane wave is locally isometric to a \emph{regular} wave, with $A(x^+)=e^{x^+F}A_0e^{-x^+F}$, or to a \emph{singular} wave, defined on the half-space $x^+>0$, with $A(x^+)=\frac{1}{(x^+)^2}e^{\log(x^+)F}A_0e^{-\log(x^+)F}$. Here $A_0$ is a symmetric matrix and the \emph{transverse rotation} $F=fJ$ is a multiple of $J=\left(\begin{smallmatrix}0&-1\\1&0\end{smallmatrix}\right)$, the matrix of the rotation $J$ of Section~\ref{se:subalgebras}, and we say that the wave is \emph{determined by} $(F,A_0)$. After a rotation of the coordinates $(x^1,x^2)$, which changes neither $F$ nor the form of $A(x^+)$, we may assume that $A_0$ is diagonal, $A_0=\operatorname{diag}[a_1,a_2]$. If $a_1=a_2$, then $A(x^+)$ does not depend on $F$, so we take $F=0$ in this case.

The regular waves with $F=0$ are locally symmetric, like the Cahen--Wallach spaces~\cite{Cahen-Wallach}, and the spaces in the Main Theorem~(a) are the singular waves with $F=0$, $a_1\neq a_2$ and $\min\{a_1,a_2\}<-\frac14$. Regular plane waves are geodesically complete, while singular ones are geodesically incomplete~\cite[Theorem~1.5-(3)]{HMZ}. The Ricci tensor of a homogeneous plane wave is $\rho=-\operatorname{tr}A(x^+)\, dx^+\circ dx^+$, and a homogeneous plane wave is locally conformally flat if and only if $A_0$ is a multiple of the identity.

The following result determines the four-dimensional homogeneous plane waves which are locally isometric to a Lorentzian Lie group. Together with Theorem~\ref{main:homogeneous}, it is the key step in the proof of the Main Theorem.

\begin{proposition}\label{pr:plane-waves}
Let $(M,g)$ be a four-dimensional homogeneous plane wave determined by $(F,A_0)$, with $F=fJ$ and $A_0=\operatorname{diag}[a_1,a_2]$, and let $\varepsilon=0$ if the wave is regular and $\varepsilon=1$ if it is singular.
\begin{enumerate}
	\item[(i)] If $F\neq0$ or $a_1=a_2$, then $(M,g)$ is locally isometric to a Lorentzian Lie group.
	\item[(ii)] If $F=0$ and $a_1\neq a_2$, then $(M,g)$ is locally isometric to a Lorentzian Lie group if and only if $\min\{a_1,a_2\}\geq-\frac{\varepsilon}{4}$, i.e., $\min\{a_1,a_2\}\geq0$ for regular waves and $\min\{a_1,a_2\}\geq-\frac14$ for singular ones.
\end{enumerate}
Moreover, whenever $(M,g)$ is locally isometric to a Lorentzian Lie group by~\textup{(i)} or~\textup{(ii)}, the equation
\begin{equation}\label{eq:pw-matrix}
K^2-\varepsilon K+[F,K]=A_0
\end{equation}
has a real solution, and, for every real solution $K$, $(M,g)$ is locally isometric to the simply connected Lie group whose Lie algebra $\mathfrak l_K=\spannew\{e_0,n,u_1,u_2\}$ is given by
\begin{equation}\label{eq:pw-group}
[e_0,n]=\varepsilon\,n,\qquad [e_0,u_j]=\textstyle\sum_i(K-F)_{ij}\,u_i,\qquad [u_1,u_2]=(K_{21}-K_{12})\,n,
\end{equation}
endowed with the left-invariant metric $2\,e^0\circ n^*+u^1\circ u^1+u^2\circ u^2$, where $\{e^0,n^*,u^1,u^2\}$ is the dual basis.
\end{proposition}

Thus $\mathfrak l_K=\mathbb Re_0\ltimes\spannew\{n,u_1,u_2\}$, where the ideal $\spannew\{n,u_1,u_2\}$ is abelian if $K$ is symmetric and a three-dimensional Heisenberg algebra otherwise. The brackets~\eqref{eq:pw-group} satisfy the Jacobi identity if and only if $(K_{21}-K_{12})(\operatorname{tr}K-\varepsilon)=0$, which is the skew-symmetric part of~\eqref{eq:pw-matrix}. For instance, the regular wave determined by $F=J$ and $A_0=\operatorname{diag}[1,-3]$ is locally isometric to a Lorentzian Lie group, with $K=\sqrt2\,J-\left(\begin{smallmatrix}0&1\\1&0\end{smallmatrix}\right)$, while the Cahen--Wallach space with the same $A_0$ is not.

The proof of Proposition~\ref{pr:plane-waves} rests on the criterion of Section~\ref{se:Lie}. We first describe a six-dimensional transitive Lie algebra $\mathfrak k$ of Killing vector fields and its isotropy algebra $\mathfrak k_p$. Lemma~\ref{le:pw-subalgebra} shows that the real solutions of~\eqref{eq:pw-matrix} correspond to subalgebras $\mathfrak l_K$ of $\mathfrak k$ complementary to $\mathfrak k_p$, Lemma~\ref{le:pw-converse} shows that, if $a_1\neq a_2$, every Lorentzian Lie group locally isometric to the wave produces a real solution of~\eqref{eq:pw-matrix}, and Lemma~\ref{le:pw-solutions} decides when~\eqref{eq:pw-matrix} has a real solution.

\subsection{Killing vector fields}
Since Proposition~\ref{pr:plane-waves} is a local statement, we may assume that $(M,g)$ is the regular wave on $\mathbb R^4$ or the singular wave on $\{x^+>0\}$, i.e., $g=2\,dx^+\circ dx^-+\langle A(x^+)\vec x,\vec x\rangle\,dx^+\circ dx^++\langle d\vec x,d\vec x\rangle$, where $\langle\cdot,\cdot\rangle$ is the Euclidean inner product of $\mathbb R^2$. Let $I=\mathbb R$ for regular waves and $I=(0,\infty)$ for singular ones, write $\partial_\pm=\partial_{x^\pm}$ and $\partial_i=\partial_{x^i}$, and denote derivatives with respect to $x^+$ by a prime.

Let $\mathcal S$ be the four-dimensional space of solutions $\varphi\colon I\to\mathbb R^2$ of the linear equation $\varphi''=A(x^+)\varphi$. A direct computation shows that $\partial_-$ and
\[
X_\varphi=\textstyle\sum_i\varphi^i(x^+)\,\partial_i-\langle\varphi'(x^+),\vec x\rangle\,\partial_-,\qquad\varphi\in\mathcal S,
\]
are Killing vector fields.
On the other hand, the form of $A(x^+)$ means that $A(x^++t)=e^{tF}A(x^+)e^{-tF}$ for regular waves and $A(e^tx^+)=e^{-2t}e^{tF}A(x^+)e^{-tF}$ for singular ones. Since $e^{tF}$ is a rotation, the maps $(x^+,x^-,\vec x)\mapsto(x^++t,x^-,e^{tF}\vec x)$, respectively $(x^+,x^-,\vec x)\mapsto(e^tx^+,e^{-t}x^-,e^{tF}\vec x)$, are isometries, and their infinitesimal generator
\[
\xi=\partial_++\textstyle\sum_i(F\vec x)^i\,\partial_i\ \ \text{(regular)},\qquad
\xi=x^+\partial_+-x^-\partial_-+\textstyle\sum_i(F\vec x)^i\,\partial_i\ \ \text{(singular)}
\]
is a Killing vector field. The brackets are
\begin{equation}\label{eq:pw-brackets}
[X_\varphi,X_\psi]=\omega(\varphi,\psi)\,\partial_-,\quad
[\partial_-,X_\varphi]=0,\quad
[\xi,X_\varphi]=X_{D\varphi},\quad
[\xi,\partial_-]=\varepsilon\,\partial_-,
\end{equation}
where $\omega(\varphi,\psi)=\langle\psi,\varphi'\rangle-\langle\varphi,\psi'\rangle$ is the Wronskian, which is a symplectic form on $\mathcal S$, and $D\varphi=\varphi'-F\varphi$ for regular waves and $D\varphi=x^+\varphi'-F\varphi$ for singular ones. In particular, $D$ maps $\mathcal S$ into $\mathcal S$. Hence $\mathfrak{heis}=\spannew\{\partial_-\}\oplus\{X_\varphi:\varphi\in\mathcal S\}$ is a five-dimensional Heisenberg algebra with center $\mathbb R\partial_-$, and $\mathfrak k=\mathfrak{heis}\oplus\mathbb R\xi$ is a six-dimensional Lie algebra of Killing vector fields in which $\mathfrak{heis}$ is an ideal (see~\cite[Section~3.3]{BO03}). These fields are complete, since their flows can be written explicitly, and they span the tangent space at every point, since $\varphi\mapsto\varphi(x^+)$ is onto $\mathbb R^2$ for every $x^+\in I$. Hence the connected subgroup $G$ of the isometry group with Lie algebra $\mathfrak k$ acts transitively.

Let $p$ be the point with $x^+=x_0$, $x^-=0$ and $\vec x=0$, where $x_0=0$ for regular waves and $x_0=1$ for singular ones, so that $A(x_0)=A_0$. The values of $\partial_-$, $\xi$ and $X_\varphi$ at $p$ are $\partial_-$, $\partial_+$ and $\sum_i\varphi^i(x_0)\partial_i$, so the isotropy algebra of $\mathfrak k$ at $p$ is $\mathfrak k_p=\{X_\varphi:\varphi(x_0)=0\}$.

\subsection{Subalgebras complementary to the isotropy}
We now look for four-dimensional subalgebras of $\mathfrak k$ complementary to $\mathfrak k_p$. The simplest candidates contain $\partial_-$ and $\xi$, together with the fields $X_\varphi$ for $\varphi$ in a plane $L\subset\mathcal S$ on which $\varphi\mapsto\varphi(x_0)$ is bijective. Since $\varphi\mapsto(\varphi(x_0),\varphi'(x_0))$ is an isomorphism from $\mathcal S$ onto $\mathbb R^2\times\mathbb R^2$, such a plane is of the form
\[
L=L_K=\{\varphi\in\mathcal S:\varphi'(x_0)=K\varphi(x_0)\}
\]
for a unique real $2\times2$ matrix $K$.

\begin{lemma}\label{le:pw-subalgebra}
Let $K$ be a real $2\times2$ matrix and let $\mathfrak l_K=\spannew\{\partial_-,\xi\}\oplus\{X_\varphi:\varphi\in L_K\}$. Then $\mathfrak k=\mathfrak k_p\oplus\mathfrak l_K$ as vector spaces. Moreover, $\mathfrak l_K$ is a subalgebra of $\mathfrak k$ if and only if $D(L_K)\subset L_K$, and this holds if and only if $K$ satisfies~\eqref{eq:pw-matrix}. In this case, $(M,g)$ is locally isometric to the Lorentzian Lie group described in Proposition~\ref{pr:plane-waves}.
\end{lemma}

\begin{proof}
Since $\mathfrak k_p$ and $L_K$ are two-dimensional and $\varphi\mapsto\varphi(x_0)$ is an isomorphism from $L_K$ onto $\mathbb R^2$, the values at $p$ of the fields in $\mathfrak l_K$ span $T_pM$, so $\mathfrak k=\mathfrak k_p\oplus\mathfrak l_K$.
By~\eqref{eq:pw-brackets}, all the brackets of elements of $\mathfrak l_K$ lie in $\mathbb R\partial_-\subset\mathfrak l_K$, except for $[\xi,X_\varphi]=X_{D\varphi}$, which lies in $\mathfrak l_K$ if and only if $D\varphi\in L_K$. Hence $\mathfrak l_K$ is a subalgebra if and only if $D(L_K)\subset L_K$.

Let $\varphi\in L_K$ and $v=\varphi(x_0)$, so that $\varphi'(x_0)=Kv$ and $\varphi''(x_0)=A_0v$, and let $\psi=D\varphi\in\mathcal S$. In both cases $\psi(x_0)=(K-F)v$ and $\psi'(x_0)=(\varepsilon K+A_0-FK)v$. Since $v$ is arbitrary, $D(L_K)\subset L_K$ if and only if $\varepsilon K+A_0-FK=K(K-F)$, which is~\eqref{eq:pw-matrix}.

Assume now that $K$ satisfies~\eqref{eq:pw-matrix}, and let $e_0=\xi$, $n=\partial_-$ and $u_j=X_{\varphi_j}$, where $\varphi_j\in L_K$ is determined by the condition that $\varphi_j(x_0)$ is the $j$-th vector of the standard basis of $\mathbb R^2$. Then $D\varphi_j=\sum_i(K-F)_{ij}\varphi_i$ and $\omega(\varphi_1,\varphi_2)=K_{21}-K_{12}$, so the brackets~\eqref{eq:pw-brackets} of $\mathfrak l_K$ are given by~\eqref{eq:pw-group}. Since the values of $e_0$, $n$ and $u_j$ at $p$ are $\partial_+$, $\partial_-$ and $\partial_j$, the inner product induced by $g_p$ on $\mathfrak l_K$ is $2\,e^0\circ n^*+u^1\circ u^1+u^2\circ u^2$. Finally, the Lie algebra of $G$ is $\mathfrak k$ with the opposite bracket, and $x\mapsto-x$ is an isomorphism between both brackets which preserves $\mathfrak l_K$, $\mathfrak k_p$ and the inner product. Hence, by Section~\ref{se:Lie}, $(M,g)$ is locally isometric to the simply connected Lie group with Lie algebra $\mathfrak l_K$ and the left-invariant metric above.
\end{proof}

\subsection{The converse}
Lemma~\ref{le:pw-subalgebra} gives a sufficient condition. To show that it is also necessary when $a_1\neq a_2$, two possibilities have to be excluded: a Lie group might come from Killing vector fields which are not in $\mathfrak k$, or from a subalgebra of $\mathfrak k$ which is not of the form $\mathfrak l_K$.

\begin{lemma}\label{le:pw-converse}
Assume $a_1\neq a_2$. If $(M,g)$ is locally isometric to a Lorentzian Lie group, then~\eqref{eq:pw-matrix} has a real solution $K$.
\end{lemma}

\begin{proof}
Let $U$ be a connected neighborhood of $p$ which is isometric to an open subset of a Lorentzian Lie group. The right-invariant vector fields of this group induce a four-dimensional Lie algebra $\mathfrak l$ of Killing vector fields on $U$ which are linearly independent at every point. We obtain $K$ from $\mathfrak l$ in four steps.

\smallskip
\noindent\emph{Step~1.}
We first show that $\mathfrak l\subset\mathfrak k$. A Killing vector field $X$ on $U$ is determined by $X(p)$ and $(\nabla X)_p$, and, if $X(p)=0$, then $(\nabla X)_p\in\mathfrak{so}(T_pM)$ annihilates the Weyl tensor at $p$. Since $a_1\neq a_2$, the Weyl tensor at $p$ is non-zero, and its stabilizer in $\mathfrak{so}(T_pM)$ has dimension at most two by Remark~\ref{re:Petrov}. Hence the Lie algebra of Killing vector fields on $U$ has dimension at most six, so it consists of the restrictions to $U$ of the fields in $\mathfrak k$. Therefore $\mathfrak l\subset\mathfrak k$, and $\mathfrak l\cap\mathfrak k_p=0$.

\smallskip
\noindent\emph{Step~2.}
Let $\mathfrak a=\mathfrak l\cap\mathfrak{heis}$. The values at $p$ of the fields in $\mathfrak{heis}$ lie in $\spannew\{\partial_-,\partial_1,\partial_2\}$, while those of the fields in $\mathfrak l$ span $T_pM$. Hence $\mathfrak l\not\subset\mathfrak{heis}$, so $\mathfrak l+\mathfrak{heis}=\mathfrak k$ and $\dim\mathfrak a=3$. Moreover, $\mathfrak l$ contains an element $\eta=\xi+X_{\psi_0}+c\,\partial_-$, with $\psi_0\in\mathcal S$ and $c\in\mathbb R$.

\smallskip
\noindent\emph{Step~3.}
We show that $\partial_-\in\mathfrak a$. Otherwise, $[\mathfrak a,\mathfrak a]\subset\mathfrak a\cap\mathbb R\partial_-=0$ by~\eqref{eq:pw-brackets}, and the projection $X_\varphi+s\,\partial_-\mapsto\varphi$ is injective on $\mathfrak a$, so the image of $\mathfrak a$ would be a three-dimensional subspace of $\mathcal S$ on which $\omega$ vanishes. This is not possible, since an isotropic subspace of a four-dimensional symplectic vector space has dimension at most two.

\smallskip
\noindent\emph{Step~4.}
By Step~3, $\mathfrak a=\mathbb R\partial_-\oplus\{X_\varphi:\varphi\in L\}$ for a two-dimensional subspace $L\subset\mathcal S$. Since $\mathfrak a\cap\mathfrak k_p=0$, we have $\varphi(x_0)\neq0$ for all $0\neq\varphi\in L$, so $L=L_K$ for a unique real matrix $K$. For $\varphi\in L_K$, the bracket $[\eta,X_\varphi]=X_{D\varphi}+\omega(\psi_0,\varphi)\,\partial_-$ belongs to $\mathfrak l$ and to the ideal $\mathfrak{heis}$, hence to $\mathfrak a$, so $D\varphi\in L_K$. Thus $D(L_K)\subset L_K$, and $K$ satisfies~\eqref{eq:pw-matrix} by Lemma~\ref{le:pw-subalgebra}.
\end{proof}

The assumption $a_1\neq a_2$ is only used in Step~1. If $a_1=a_2$, the wave has further Killing vector fields, such as the rotation $x^1\partial_2-x^2\partial_1$, but no converse is needed in that case, since~\eqref{eq:pw-matrix} always has a real solution by Lemma~\ref{le:pw-solutions}. Steps~2--4 show that every subalgebra of $\mathfrak k$ complementary to $\mathfrak k_p$ contains $\partial_-$ and $\{X_\varphi:\varphi\in L_K\}$ for some solution $K$ of~\eqref{eq:pw-matrix}.

\subsection{The matrix equation}
It remains to decide when~\eqref{eq:pw-matrix} has a real solution.

\begin{lemma}\label{le:pw-solutions}
Let $F=fJ$, $A_0=\operatorname{diag}[a_1,a_2]$ and $\varepsilon\in\{0,1\}$.
\begin{enumerate}
\item[(i)] $K$ satisfies~\eqref{eq:pw-matrix} with $\varepsilon=1$ if and only if $K-\frac12\operatorname{Id}$ satisfies~\eqref{eq:pw-matrix} with $\varepsilon=0$ and $A_0$ replaced by $A_0+\frac14\operatorname{Id}$.
\item[(ii)] Equation~\eqref{eq:pw-matrix} has a real solution if and only if $F\neq0$, or $a_1=a_2$, or $\min\{a_1,a_2\}\geq-\frac{\varepsilon}{4}$.
\end{enumerate}
\end{lemma}

\begin{proof}
Assertion~(i) follows from $(K-\frac12\operatorname{Id})^2=K^2-K+\frac14\operatorname{Id}$. Hence it suffices to prove~(ii) for $\varepsilon=0$, i.e., for the equation $K^2+[F,K]=A_0$, which we consider in three cases.

If $F=0$ and $a_1\neq a_2$, any solution of $K^2=A_0$ commutes with $A_0$, so it is diagonal with $K_{ii}^2=a_i$, and hence $a_1,a_2\geq0$. Conversely, if $a_1,a_2\geq0$, then $K=\operatorname{diag}[\sqrt{a_1},\sqrt{a_2}]$ is a solution.
If $a_1=a_2=a$, then $K=\sqrt a\operatorname{Id}$ if $a\geq0$ and $K=\sqrt{-a}\,J$ if $a<0$ are solutions.

Let $f\neq0$, and let $E=\operatorname{diag}[1,-1]$ and $S=\left(\begin{smallmatrix}0&1\\1&0\end{smallmatrix}\right)$, so that $\{\operatorname{Id},E,S,J\}$ is a basis of $\mathfrak{gl}(2,\mathbb R)$. Writing $K=m\operatorname{Id}+b_1E+b_2S+kJ$ and $A_0=\alpha\operatorname{Id}+\beta E$, with $\alpha=\frac12(a_1+a_2)$ and $\beta=\frac12(a_1-a_2)$, a direct computation gives
\[
K^2+[F,K]=(m^2+b_1^2+b_2^2-k^2)\operatorname{Id}+2(mb_1-fb_2)E+2(mb_2+fb_1)S+2mk\,J,
\]
so the equation $K^2+[F,K]=A_0$ amounts to
\[
m^2+b_1^2+b_2^2-k^2=\alpha,\qquad mb_1-fb_2=\tfrac12\beta,\qquad mb_2+fb_1=0,\qquad mk=0.
\]
The second and third equations give $(b_1,b_2)=\frac{\beta}{2(m^2+f^2)}(m,-f)$, so that $b_1^2+b_2^2=\frac{\beta^2}{4(m^2+f^2)}$. Let $\chi=(a_1-a_2)^2-8(a_1+a_2)f^2=4\beta^2-16\alpha f^2$.
If $\chi\geq0$, then $m=0$ and $k=\frac{\sqrt\chi}{4f}$ satisfy the first equation, and $K=-\frac{\beta}{2f}S+\frac{\sqrt\chi}{4f}J$ is a solution.
If $\chi<0$, then for $k=0$ and $u=m^2$ the first equation becomes $4u^2+4(f^2-\alpha)u+\frac14\chi=0$, which has a positive root $u$, since its constant term is negative, and $K=m\operatorname{Id}+\frac{\beta}{2(m^2+f^2)}(mE-fS)$, with $m=\sqrt u$, is a solution.
\end{proof}

\begin{proof}[Proof of Proposition~\ref{pr:plane-waves}]
By Lemma~\ref{le:pw-subalgebra}, the wave is locally isometric to the Lorentzian Lie group given by~\eqref{eq:pw-group} whenever~\eqref{eq:pw-matrix} has a real solution, and by Lemma~\ref{le:pw-solutions}-(ii) this is the case if $F\neq0$, or $a_1=a_2$, or $\min\{a_1,a_2\}\geq-\frac{\varepsilon}{4}$. Conversely, if $F=0$, $a_1\neq a_2$ and the wave is locally isometric to a Lorentzian Lie group, then~\eqref{eq:pw-matrix} has a real solution by Lemma~\ref{le:pw-converse}, and hence $\min\{a_1,a_2\}\geq-\frac{\varepsilon}{4}$ by Lemma~\ref{le:pw-solutions}-(ii).
\end{proof}

\begin{remark}\label{re:conformal-correspondence}\rm
By Lemma~\ref{le:pw-solutions}-(i) and Proposition~\ref{pr:plane-waves}, the singular wave determined by $(F,A_0)$ is locally isometric to a Lorentzian Lie group if and only if so is the regular wave determined by $(F,A_0+\frac14\operatorname{Id})$. This reflects the conformal correspondence between singular and regular waves observed in~\cite[Theorem~5]{HS}, by which the coordinate transformation $\tilde x^+=\log x^+$, $\tilde x^-=x^-+\|\vec x\|^2/(4x^+)$, $\tilde x^i=x^i/\sqrt{x^+}$ transforms the singular wave $g$ determined by $(F,A_0)$ into $g=e^{\tilde x^+}\tilde g$, where $\tilde g$ is the regular wave determined by $(F,A_0+\frac14\operatorname{Id})$. It also relates the threshold $-\frac14$ for singular waves to the threshold $0$ for regular ones, as in dimension three~\cite{Zeghib}.
\end{remark}

\begin{remark}\label{re:pp-wave-groups}\rm
The non-flat four-dimensional Lorentzian Lie groups which are plane waves were classified, up to homothety, in~\cite[Theorem~1.1]{GRV-ppwave}. They are semi-direct extensions of the abelian group $\mathbb R^3$ or of the Heisenberg group, or their Lie algebra is $\mathfrak{aff}(\mathbb C)$. A comparison of the Lie brackets shows that the Lie algebra of each of those extensions is $\mathfrak l_K$, or the subalgebra of $\mathfrak k$ obtained from $\mathfrak l_K$ by replacing $\xi$ with $\xi+X_\psi$, where $\psi\in\mathcal S$ and $\psi(x_0)=0$. The Lie algebra $\mathfrak{aff}(\mathbb C)$ is not of that form, and it occurs only for the Cahen--Wallach spaces with $A_0=a\operatorname{Id}$ and $a>0$, for which the rotation $x^1\partial_2-x^2\partial_1$ is a Killing vector field that does not belong to $\mathfrak k$. These spaces are also locally isometric to Lie groups~\eqref{eq:pw-group}, such as the one given by $K=\sqrt a\operatorname{Id}$. Finally, the necessity in Proposition~\ref{pr:plane-waves}-(ii) can also be derived from~\cite[Theorem~1.1]{GRV-ppwave} and Lemma~\ref{le:pw-solutions}-(ii), whereas Lemma~\ref{le:pw-converse} proves it without using that classification.
\end{remark}

\section{The non-reductive spaces $g_\kappa$}\label{se:gkappa}
 Recall from~\eqref{eq: null isotropy non-reductive} and~\eqref{eq: null non-reductive} that the non-reductive pair which is not covered by Proposition~\ref{pr: null admissible non-reductive} (the pair $1.4^1(4)$ in Komrakov's list) is given, in the basis $\{e_1,u_1,u_2,u_3,u_4\}$ of $\mathfrak{g}$, by $\mathfrak{h}=\spannew\{e_1\}$ and the non-zero brackets
\[
\begin{array}{@{}l@{\qquad}l@{\qquad}l@{}}
[e_1,u_2]=u_1, & [e_1,u_3]=u_2, & [e_1,u_4]=e_1,\\[3pt]
[u_1,u_4]=2u_1, & [u_2,u_3]=-e_1, & [u_2,u_4]=u_2 .
\end{array}
\]
 The transformation $(z_1,z_2,z_3,z_4,z_5)=(-u_1,u_2,e_1,u_4,u_3)$ identifies it with the non-reductive space (A3$_+$), i.e., the pair A3 with $\varepsilon=1$ in~\cite[Theorem~2.3]{FR}, the isotropy being $\spannew\{z_3\}$. Its isotropy acts on $\mathfrak{g}/\mathfrak{h}$ as in~\eqref{eq: null isotropy}, so its $G$-invariant Lorentzian metrics are the same as in the proof of Lemma~\ref{re:Remark3.6} (see Section~\ref{se:Nomizu}), namely $g=2a\,u^1\circ u^3-a\,u^2\circ u^2+b\,u^3\circ u^3+2c\,u^3\circ u^4+d\,u^4\circ u^4$, with $a<0<d$.

\begin{proposition}\label{pr:gkappa-realization}
Let $(\mathfrak{g},\mathfrak{h})$ be the pair given by~\eqref{eq: null isotropy non-reductive} and~\eqref{eq: null non-reductive}. Every homogeneous space corresponding to $(\mathfrak{g},\mathfrak{h})$ is locally homothetic to $(\mathbb{R}^4_+,g_\kappa)$ for some $\kappa\in\mathbb{R}$, where $g_\kappa$ is the metric in the Main Theorem~(b). Conversely, for every $\kappa\in\mathbb{R}$, $(\mathbb{R}^4_+,g_\kappa)$ is a homogeneous space corresponding to this pair.
\end{proposition}

\begin{proof}
 A direct verification shows that the maps
\[
\begin{aligned}
(e_1,u_1,u_2,u_3,u_4)\mapsto\bigl(&\alpha e_1,\ \sigma\alpha^2u_1,\ \sigma\alpha(u_2+\gamma u_1),\\
&\sigma(u_3+\gamma u_2+\tfrac12\gamma^2u_1),\ u_4+\gamma e_1+\beta u_1\bigr),
\end{aligned}
\]
 with $\alpha\neq0$, $\sigma=\pm1$ and $\beta,\gamma\in\mathbb{R}$, are automorphisms of $\mathfrak{g}$ which preserve $\mathfrak{h}$. Since the pair and the inner product on $\mathfrak{g}/\mathfrak{h}$ determine the metric locally (Section~\ref{se:strategy}), each of them induces a local isometry between the $G$-invariant metrics determined by the parameters $(a,b,c,d)$ and $(\alpha^2a,b,\sigma(c+\beta a),d)$. Taking $\sigma=1$, $\gamma=0$, $\beta=-c/a$ and $\alpha=\sqrt{d/|a|}$, the latter are $(-d,b,0,d)$. Hence any $G$-invariant metric is locally homothetic to the one determined by $(a,b,c,d)=(-1,\kappa,0,1)$, with $\kappa=b/d\in\mathbb{R}$.

 Let $g_\kappa$ be the metric in the Main Theorem~(b), defined on the half-space $\mathbb{R}^4_+$. The vector fields
 \[
 \begin{alignedat}{2}
 e_1&=\sin x^+\,\partial_1-x^1\cos x^+\,\partial_-,&\qquad u_2&=-\cos x^+\,\partial_1-x^1\sin x^+\,\partial_-,\\
 u_1&=-\partial_-,\qquad u_3=\partial_+,&\qquad u_4&=2x^-\partial_-+x^1\partial_1+x^2\partial_2
 \end{alignedat}
 \]
 are Killing vector fields of $g_\kappa$. Indeed, the coefficients of $g_\kappa$ do not depend on $x^+$ and $x^-$, the flow of $u_4$ consists of the dilations $(x^+,x^-,x^1,x^2)\mapsto(x^+,e^{2t}x^-,e^tx^1,e^tx^2)$, which preserve $g_\kappa$, and $e_1$ and $u_2$ are Killing vector fields of the Cahen--Wallach space $(x^2)^2g_\kappa$ (Section~\ref{se:ondas-planas-gl}) which preserve the function $x^2$. They also satisfy the brackets of the pair given at the beginning of this section, so we denote them as the elements of the basis of $\mathfrak{g}$. Since they are complete and span the tangent space at every point, $(\mathbb{R}^4_+,g_\kappa)$ is a homogeneous space. Moreover, $e_1$ vanishes at the point $p=(0,0,0,1)$, where $u_1$, $u_2$, $u_3$, $u_4$ take the values $-\partial_-$, $-\partial_1$, $\partial_+$, $\partial_2$. The Lie algebra of the group generated by their flows is $\mathfrak{g}$ with the opposite bracket, but $x\mapsto-x$ is an isomorphism between both brackets which preserves $\mathfrak{h}$ and every inner product on $\mathfrak{g}/\mathfrak{h}$ (see the proof of Lemma~\ref{le:pw-subalgebra}). Thus $(\mathbb{R}^4_+,g_\kappa)$ is a homogeneous space corresponding to the pair $(\mathfrak{g},\mathfrak{h})$, and its metric is the $G$-invariant metric determined by $(a,b,c,d)=(-1,\kappa,0,1)$.
\end{proof}

 Under the identification with (A3$_+$) above, $g_\kappa$ corresponds to the parameters $(a,b,c,q)=(1,1,0,\kappa)$ in~\cite[Theorem~3.2]{CFZ}, where it is given by
 \[
 g_\kappa=e^{2x_3}\bigl(2\,dx_1\circ dx_4+\cos^2x_4\,dx_2\circ dx_2\bigr)+dx_3\circ dx_3+\kappa\,dx_4\circ dx_4
 \]
 on the open set $\{\cos x_4\neq0\}$ of $\mathbb{R}^4$, and the change of variables
 \[
 (x^+,x^-,x^1,x^2)=\bigl(x_4,\;x_1+\tfrac12\sin x_4\cos x_4\,x_2^2,\;x_2\cos x_4,\;e^{-x_3}\bigr)
 \]
 transforms this expression into the one in the Main Theorem~(b).

 The metric $g_\kappa$ is conformal, with conformal factor $(x^2)^{-2}$, to the Cahen--Wallach space determined by $F=0$ and $A_0=\operatorname{diag}[-1,\kappa]$ (Section~\ref{se:ondas-planas-gl}), so $g_\kappa$ is locally conformally flat if and only if $\kappa=-1$. Moreover, a direct calculation shows that the Ricci tensor is $\rho=-3\,g_\kappa+(\kappa+1)\,dx^+\circ dx^+$. Since $dx^+$ is null, the scalar curvature is $\tau=-12$, and $g_\kappa$ is Einstein if and only if $\kappa=-1$, in which case it has constant sectional curvature.

 \begin{lemma}\label{le:killing-gkappa}
 For $\kappa\neq-1$, the Lie algebra of Killing vector fields of any connected open subset of $(\mathbb{R}^4_+,g_\kappa)$ is $\mathfrak{g}$.
 \end{lemma}

 \begin{proof}
 Let $X$ be a Killing vector field on a connected open subset $U$ of $\mathbb{R}^4_+$. Since $\rho=-3\,g_\kappa+(\kappa+1)\,dx^+\circ dx^+$ and $\kappa\neq-1$, the flow of $X$ preserves $dx^+\circ dx^+$, so $\mathcal{L}_Xdx^+=0$. Moreover, a direct calculation gives $\nabla dx^+=\frac{2}{x^2}\,dx^+\circ dx^2$, and $X$ preserves the Levi-Civita connection, so $\mathcal{L}_X\big(\frac{1}{x^2}\,dx^2\big)=0$ as well. If $X$ vanishes at a point $p\in U$, then $X$ is determined by $(\nabla X)_p\in\mathfrak{so}(T_pU)$, which, by the previous identities, vanishes on the null vector $\partial_-$ and on the spacelike vector $\partial_2$. The elements of $\mathfrak{so}(T_pU)$ with this property form a one-dimensional subspace. Hence the Lie algebra of Killing vector fields of $U$ has dimension at most five, and it consists of the restrictions of the fields in $\mathfrak{g}$.
 \end{proof}

\begin{corollary}\label{co:kappa-essential}
Let $\kappa,\kappa'\neq-1$. If there is a homothety between non-empty open subsets of $(\mathbb{R}^4_+,g_\kappa)$ and $(\mathbb{R}^4_+,g_{\kappa'})$, then $\kappa=\kappa'$.
\end{corollary}

\begin{proof}
Let $\psi$ be such a homothety, with $\psi^*g_{\kappa'}=\lambda\,g_\kappa$ for some $\lambda>0$. Since both spaces are homogeneous, we may assume that $\psi$ is defined on a connected neighborhood of the point $p=(0,0,0,1)$ and that $\psi(p)=p$. A homothety maps Killing vector fields to Killing vector fields, so, by Lemma~\ref{le:killing-gkappa}, $\psi$ induces an automorphism of $\mathfrak{g}$ which preserves the isotropy algebra $\mathfrak{h}$ at $p$. A straightforward calculation, using that every automorphism of $\mathfrak{g}$ preserves $[\mathfrak{g},\mathfrak{g}]=\spannew\{e_1,u_1,u_2\}$ and its center $\mathbb{R}u_1$, shows that every automorphism of $\mathfrak{g}$ which preserves $\mathfrak{h}$ is one of the maps in the proof of Proposition~\ref{pr:gkappa-realization}. These maps do not change the parameters $b$ and $d$, and the metrics $\lambda\,g_\kappa$ and $g_{\kappa'}$ are determined by $(-\lambda,\lambda\kappa,0,\lambda)$ and $(-1,\kappa',0,1)$, respectively. Hence $\lambda=1$ and $\kappa'=\kappa$.
\end{proof}

 The pair $(\mathfrak{g},\mathfrak{h})$ is not reductive, since $e_1=[e_1,u_4]$ belongs to the image of $\operatorname{ad}(e_1)$, and this image would be contained in any $\operatorname{ad}(\mathfrak{h})$-invariant complement of $\mathfrak{h}$. However, this does not by itself exclude that $g_\kappa$ is locally isometric to a reductive homogeneous space, as happens for $\kappa=-1$. We now show that this is not the case for $\kappa\neq-1$.

 \begin{proposition}\label{prop:no-homogeneous-structure}
 	For $\kappa\neq-1$, no non-empty open subset of $(\mathbb{R}^4_+,g_\kappa)$ is isometric to an open subset of a reductive homogeneous space.
 \end{proposition}

 \begin{proof}
Let $\kappa\neq-1$, and assume that a connected open subset $U$ of $(\mathbb{R}^4_+,g_\kappa)$ is isometric to an open subset of a reductive homogeneous space $K/L$. We may assume that $K$ acts effectively, replacing $K$ and $L$ by their quotients by the kernel of the action, since the projection of an $\operatorname{Ad}(L)$-invariant complement of the Lie algebra of $L$ is again an invariant complement. Since $(\mathbb{R}^4_+,g_\kappa)$ is homogeneous, we may assume that the point $p=(0,0,0,1)$ belongs to $U$. By Lemma~\ref{le:killing-gkappa}, the fundamental vector fields of the action of $K$ identify the Lie algebra $\mathfrak{k}$ of $K$ with a subalgebra of $\mathfrak{g}$ which spans the tangent space at $p$, and whose isotropy algebra $\mathfrak{k}\cap\mathfrak{h}$ admits an $\operatorname{ad}(\mathfrak{k}\cap\mathfrak{h})$-invariant complement in $\mathfrak{k}$. If $\mathfrak{k}=\mathfrak{g}$, this is not possible, since the pair $(\mathfrak{g},\mathfrak{h})$ is not reductive. Otherwise $\dim\mathfrak{k}=4$ and $\mathfrak{k}\cap\mathfrak{h}=0$, so $\mathfrak{k}$ is a subalgebra of $\mathfrak{g}$ complementary to $\mathfrak{h}$, spanned by $u_i+t_ie_1$, $i=1,\dots,4$, for some $t_i\in\mathbb{R}$, and an element of $\mathfrak{k}$ is determined by its component in $\spannew\{u_1,\dots,u_4\}$. Hence
\[
[u_1+t_1e_1,u_2+t_2e_1]=t_1u_1
\]
coincides with $t_1(u_1+t_1e_1)$, which gives $t_1=0$ and $u_1\in\mathfrak{k}$. Then
\[
[u_2+t_2e_1,u_3+t_3e_1]=-t_3u_1+t_2(u_2+t_2e_1)-(1+t_2^2)e_1
\]
shows that $e_1\in\mathfrak{k}$, which is a contradiction.
\end{proof}

 In particular, for $\kappa\neq-1$ no metric homothetic to $g_\kappa$ is locally symmetric or locally isometric to a Lorentzian Lie group. Moreover, no such metric is a plane wave, since the scalar curvature of a homogeneous plane wave vanishes (Section~\ref{se:ondas-planas-gl}). This shows that the metrics $g_\kappa$ cannot be omitted in Theorem~\ref{main:homogeneous}.

Finally, we determine the metrics $g_\kappa$ which are geodesically complete. Recall that the singular plane waves in the Main Theorem~(a) are geodesically incomplete (Section~\ref{se:ondas-planas-gl}).

\begin{proposition}\label{pr:gkappa-complete}
The homogeneous space $(\mathbb{R}^4_+,g_\kappa)$ is geodesically complete if and only if $\kappa<0$.
\end{proposition}

\begin{proof}
Let $\gamma(s)=(x^+(s),x^-(s),x^1(s),x^2(s))$ be a geodesic and let $\varepsilon=g_\kappa(\dot\gamma,\dot\gamma)$, which is constant. Since $\partial_+$ and $\partial_-$ are Killing vector fields,
\[
E=g_\kappa(\dot\gamma,\partial_-)=\frac{\dot x^+}{(x^2)^2}
\quad\text{and}\quad
P=g_\kappa(\dot\gamma,\partial_+)=\frac{\dot x^-+\big(\kappa(x^2)^2-(x^1)^2\big)\dot x^+}{(x^2)^2}
\]
are constant along $\gamma$. Substituting $\dot x^+$ and $\dot x^-$ in $g_\kappa(\dot\gamma,\dot\gamma)=\varepsilon$, we get
\begin{equation}\label{eq:gkappa-energy}
(\dot x^1)^2+(\dot x^2)^2=\varepsilon(x^2)^2-2EP(x^2)^4+\kappa E^2(x^2)^6-E^2(x^1)^2(x^2)^4 .
\end{equation}

Assume $\kappa<0$. Then~\eqref{eq:gkappa-energy} gives
\[
(\dot x^1)^2+(\dot x^2)^2+|\kappa|E^2(x^2)^6\leq|\varepsilon|(x^2)^2+2|EP|(x^2)^4 .
\]
If $E\neq0$, it follows that $|\kappa|E^2(x^2)^4\leq|\varepsilon|+2|EP|(x^2)^2$, so $x^2$ is bounded along $\gamma$, while if $E=0$ the last term on the right-hand side vanishes. In both cases there is a constant $C$ such that $|\dot x^2|\leq Cx^2$, i.e., $\big|\frac{d}{ds}\log x^2\big|\leq C$. Hence, on any bounded interval of the domain of $\gamma$, $x^2$ takes values in a compact subset of $(0,\infty)$, so $\dot x^1$ and $\dot x^2$ are bounded by the inequality above, and then so are $x^1$, $\dot x^+=E(x^2)^2$ and $\dot x^-=P(x^2)^2-\big(\kappa(x^2)^2-(x^1)^2\big)E(x^2)^2$. Thus $\gamma$ and $\dot\gamma$ remain in a compact subset of the tangent bundle of $\mathbb{R}^4_+$ on any bounded interval, which shows that $\gamma$ is defined on the whole real line.

Assume now $\kappa\geq0$, and let $\gamma$ be a timelike geodesic, parametrized so that $\varepsilon=-1$. The geodesic equation for the coordinate $x^2$ reads $\frac{d}{ds}\big(\dot x^2/(x^2)^2\big)=1/x^2+\kappa E^2(x^2)^3$, so that $w=1/x^2$ satisfies
\[
\ddot w=-w-\frac{\kappa E^2}{w^3}\leq-w .
\]
If $\gamma$ were defined on an interval $[s_1,s_1+\pi]$, then the function $f(s)=\dot w(s)\sin(s-s_1)-w(s)\cos(s-s_1)$ would satisfy $f'(s)=\big(\ddot w(s)+w(s)\big)\sin(s-s_1)\leq0$ on this interval, which is not possible, since $f(s_1)=-w(s_1)<0$ and $f(s_1+\pi)=w(s_1+\pi)>0$. Hence no timelike geodesic is defined on an interval of length $\pi$, and $(\mathbb{R}^4_+,g_\kappa)$ is not geodesically complete.
\end{proof}

\section{Proofs of the main results and further remarks}\label{se:proofs}
We first complete the proof of Theorem~\ref{main:homogeneous} and prove the Main Theorem. Then we describe the isotropy of the exceptional spaces (Proposition~\ref{pr:isotropy-exceptions}) and prove the two corollaries. We conclude with the locally symmetric spaces which are not locally isometric to a Lorentzian Lie group (Proposition~\ref{pr:loc-sym}).

\begin{proof}[Proof of Theorem~\ref{main:homogeneous}]
Let $(M,g)=G/H$ be as in Section~\ref{se:strategy}. If $\dim\mathfrak{h}=0$, then $(M,g)$ is locally isometric to a Lorentzian Lie group, and if $\dim\mathfrak{h}\geq3$, then it is locally symmetric or a plane wave (Section~\ref{se:higher-dimensional}). Let $1\leq\dim\mathfrak{h}\leq2$. If the isotropy contains a boost or a loxodromic element, then the pair $(\mathfrak{g},\mathfrak{h})$ is admissible by Propositions~\ref{pr: boost admissible},~\ref{pr: loxodromic admissible},~\ref{pr: boost rotation admissible} and~\ref{pr: boost null admissible}. If it is spanned by a spatial rotation, then $(\mathfrak{g},\mathfrak{h})$ is admissible by Proposition~\ref{pr: rotation admissible}, unless it is the pair given by~\eqref{eq: rotation exceptional}, which gives rise to locally symmetric spaces (Remark~\ref{re:rotation exceptional}). If it is generated by null rotations, then, by Propositions~\ref{pr: null admissible},~\ref{pr: null admissible non-reductive},~\ref{pr: two null admissible} and~\ref{pr: two null admissible non-reductive}, either $(\mathfrak{g},\mathfrak{h})$ is admissible or $(M,g)$ is a plane wave, except for the pair given by~\eqref{eq: null isotropy non-reductive} and~\eqref{eq: null non-reductive}, whose homogeneous spaces are locally homothetic to $(\mathbb{R}^4_+,g_\kappa)$ for some $\kappa\in\mathbb{R}$ (Proposition~\ref{pr:gkappa-realization}), where $g_{-1}$ has constant sectional curvature (Section~\ref{se:gkappa}). Finally, in the admissible case $(M,g)$ is locally isometric to a Lorentzian Lie group or locally symmetric (Section~\ref{se:Lie}).
\end{proof}

\begin{proof}[Proof of the Main Theorem]
Assume that $(M,g)$ is a four-dimensional homogeneous Lorentzian manifold which is neither locally symmetric nor locally isometric to a Lorentzian Lie group. By Theorem~\ref{main:homogeneous}, $(M,g)$ is locally isometric to a homogeneous plane wave, or locally homothetic to $(\mathbb{R}^4_+,g_\kappa)$ with $\kappa\neq-1$.
In the first case, let $(F,A_0)$ be the data of the plane wave, with $F=fJ$ and $A_0=\operatorname{diag}[a_1,a_2]$. By Proposition~\ref{pr:plane-waves}-(i), one has $F=0$ and $a_1\neq a_2$. Since the regular waves with $F=0$ are locally symmetric, the plane wave is singular, and Proposition~\ref{pr:plane-waves}-(ii) gives $\min\{a_1,a_2\}<-\frac14$. Hence $(M,g)$ is locally isometric to one of the spaces in~(a) or~(b).

Conversely, the singular waves in~(a) are not locally isometric to a Lorentzian Lie group by Proposition~\ref{pr:plane-waves}-(ii), and they are not locally symmetric, since a direct computation shows that their curvature tensor satisfies $\nabla R=-\frac{2}{x^+}dx^+\otimes R$, and $R\neq0$ as $A_0\neq0$. Finally, the spaces in~(b) are neither locally symmetric nor locally isometric to a Lorentzian Lie group by Proposition~\ref{prop:no-homogeneous-structure}.
\end{proof}

The proof of Theorem~\ref{main:homogeneous} also shows that the exceptional spaces in the Main Theorem only arise from null rotations.

\begin{proposition}\label{pr:isotropy-exceptions}
Let $(M,g)$ be one of the spaces in the Main Theorem, let $\mathfrak{g}$ be its Lie algebra of Killing vector fields and let $\mathfrak{h}$ be the isotropy algebra at a point $p\in M$. If $(M,g)$ is one of the plane waves in~(a), then $\mathfrak{h}$ acts on $T_pM$ as $\spannew\{N_1,N_2\}$ and the pair $(\mathfrak{g},\mathfrak{h})$ is reductive. If $(M,g)$ is one of the spaces in~(b), then $\mathfrak{h}$ acts on $T_pM$ as $\spannew\{N_1\}$ and the pair $(\mathfrak{g},\mathfrak{h})$ is not reductive.
\end{proposition}

\begin{proof}
By the Main Theorem, $(M,g)$ is neither locally symmetric nor locally isometric to a Lorentzian Lie group, so the pair $(\mathfrak{g},\mathfrak{h})$ is not admissible, and in particular $\mathfrak{h}\neq0$. If $\dim\mathfrak{h}\geq3$, then $(M,g)$ is locally symmetric or a locally conformally flat plane wave (Section~\ref{se:higher-dimensional}), and the latter is locally isometric to a Lorentzian Lie group by Proposition~\ref{pr:plane-waves}-(i), which is not possible. If $1\leq\dim\mathfrak{h}\leq2$, then, by Propositions~\ref{pr: boost admissible},~\ref{pr: loxodromic admissible},~\ref{pr: boost rotation admissible},~\ref{pr: boost null admissible},~\ref{pr: rotation admissible} and~\ref{pr: two null admissible non-reductive} and Remark~\ref{re:rotation exceptional}, the isotropy acts on $T_pM$ as $\spannew\{N_1\}$, or as $\spannew\{N_1,N_2\}$ with $(\mathfrak{g},\mathfrak{h})$ reductive.

For the plane waves in~(a), $\mathfrak{g}$ contains a five-dimensional Heisenberg algebra whose orbits are the null hypersurfaces $x^+=\text{const}$ (Section~\ref{se:ondas-planas-gl}). Since $\mathfrak{g}$ acts transitively, it follows that $\dim\mathfrak{g}\geq6$ and $\dim\mathfrak{h}\geq2$, so $\mathfrak{h}$ acts on $T_pM$ as $\spannew\{N_1,N_2\}$ and the pair $(\mathfrak{g},\mathfrak{h})$ is reductive. For the spaces in~(b), $\mathfrak{g}$ is the Lie algebra of the pair given by~\eqref{eq: null isotropy non-reductive} and~\eqref{eq: null non-reductive} (Lemma~\ref{le:killing-gkappa}), whose isotropy acts as a null rotation and which is not reductive (Section~\ref{se:gkappa}).
\end{proof}

\begin{proof}[Proof of Corollary~\ref{co:C}]
Locally symmetric spaces and Lorentzian Lie groups are locally isometric to reductive homogeneous spaces (see~\cite[Chapter~XI, Section~3]{KN} for the former), and so are the plane waves in the Main Theorem~(a), by Proposition~\ref{pr:isotropy-exceptions}. Hence, by the Main Theorem, a four-dimensional homogeneous Lorentzian manifold which is not locally homothetic to $(\mathbb{R}^4_+,g_\kappa)$ for any $\kappa\neq-1$ is locally isometric to a reductive homogeneous space. The converse follows from Proposition~\ref{prop:no-homogeneous-structure}, since a homothetic rescaling of an invariant metric on a reductive homogeneous space is again an invariant metric.
\end{proof}

\begin{proof}[Proof of Corollary~\ref{co:CE}]
A conformally Einstein locally symmetric Lorentzian four-manifold is Einstein, locally conformally flat or a plane wave~\cite[Section~3.1]{TransfGroups}, and the spaces in the Main Theorem~(a) are plane waves. Hence, by the Main Theorem, a non-trivial conformally Einstein four-dimensional homogeneous Lorentzian manifold is locally homothetic to $(\mathbb{R}^4_+,g_\kappa)$ for some $\kappa\neq-1$, or it is locally isometric to a Lorentzian Lie group, whose metric is then homothetic to one of those listed in~\cite[Section~3.1]{TransfGroups}. Conversely, being non-trivial conformally Einstein is invariant under homotheties, the left-invariant metrics listed in~\cite[Section~3.1]{TransfGroups} are non-trivial conformally Einstein, and so are the metrics $g_\kappa$ with $\kappa\neq-1$. Indeed, they are conformal to plane waves, and hence conformally Einstein~\cite[Proposition~8.1]{Leistner}, they are neither Einstein nor locally conformally flat, and they are not plane waves, since their scalar curvature is $\tau=-12$ (Section~\ref{se:gkappa}).
\end{proof}

We now describe the locally symmetric spaces which are not locally isometric to a Lorentzian Lie group. Together with the Main Theorem, this determines all the four-dimensional homogeneous Lorentzian manifolds which are not locally isometric to a Lorentzian Lie group.

\begin{proposition}\label{pr:loc-sym}
A four-dimensional locally symmetric Lorentzian manifold is locally isometric to a Lorentzian Lie group if and only if it is not locally isometric to one of the following spaces:
\begin{enumerate}
	\item[(i)] a product $\mathbb{S}^2(c)\times N$ of a round sphere and a Lorentzian surface $N$ of constant curvature;
	\item[(ii)] a Cahen--Wallach symmetric space $2dx^+\circ dx^-+\big(a_1(x^1)^2+a_2(x^2)^2\big)dx^+\circ dx^++dx^1\circ dx^1+dx^2\circ dx^2$ with $a_1\neq a_2$ and $\min\{a_1,a_2\}<0$.
\end{enumerate}
\end{proposition}

\begin{proof}
By the de Rham--Wu decomposition theorem and~\cite{Cahen-Wallach}, a four-dimensional locally symmetric Lorentzian manifold is locally a product of spaces of constant sectional curvature or a Cahen--Wallach space, possibly with a zero eigenvalue. For the latter, which are the regular plane waves with $F=0$, the result is Proposition~\ref{pr:plane-waves}. In the former case, each factor is a Riemannian or Lorentzian space of constant sectional curvature and dimension $k\leq4$ and, unless it is the sphere $\mathbb{S}^2$, it is locally isometric to a Lie group with a left-invariant metric: an abelian group in the flat case, $SU(2)$ for $\mathbb{S}^3$, and otherwise, up to homothety, the solvable group with Lie algebra $[e_k,e_i]=e_i$, $1\leq i<k$, with $\{e_1,\dots,e_k\}$ orthonormal, which has curvature $-1$ if the metric is Riemannian, $1$ if $e_k$ is timelike and $-1$ if $e_1$ is timelike. Hence every product without an $\mathbb{S}^2$-factor is locally isometric to a Lorentzian Lie group, and the remaining products are the spaces in~(i).

Finally, if $\mathbb{S}^2(c)\times N$ were locally isometric to a Lorentzian Lie group, the right-invariant vector fields would give a four-dimensional Lie algebra $\mathfrak{k}$ of Killing vector fields acting locally transitively. Killing vector fields preserve the decomposition of the tangent bundle into the two factors, since $T\mathbb{S}^2(c)$ is the only two-dimensional positive definite subspace of the tangent space which is invariant under the local holonomy algebra. Hence the Lie algebra of Killing vector fields of any connected open subset of $\mathbb{S}^2(c)\times N$ consists of the restrictions of the fields in $\mathfrak{so}(3)\oplus\mathfrak{i}(N)$, where $\mathfrak{i}(N)$ is the three-dimensional Lie algebra of Killing vector fields of $N$. Since $\mathfrak{k}$ acts locally transitively, its projections onto $\mathfrak{so}(3)$ and $\mathfrak{i}(N)$ have dimension at least two, and the former is surjective, as the proper subalgebras of $\mathfrak{so}(3)$ have dimension at most one. Hence $\mathfrak{k}\cap(\mathfrak{so}(3)\oplus0)$ is an ideal of $\mathfrak{k}$ of dimension one or two, whose projection would be a proper non-zero ideal of $\mathfrak{so}(3)$, which is not possible.
\end{proof}

\begin{remark}\label{re:CZ}\rm
Since locally symmetric spaces are Ricci-parallel, the Main Theorem determines the four-dimensional homogeneous Lorentzian manifolds which are neither Ricci-parallel nor locally isometric to a Lorentzian Lie group. Up to local isometry, they are exactly the spaces in~(a) with $a_1+a_2\neq0$ and the spaces in~(b). Indeed, the Ricci tensor of the spaces in~(a) is $\rho=-\frac{a_1+a_2}{(x^+)^2}\,dx^+\circ dx^+$, which is parallel if and only if $a_1+a_2=0$, since $dx^+$ is parallel, while the metrics $g_\kappa$ with $\kappa\neq-1$ are not Ricci-parallel, since $\rho=-3\,g_\kappa+(\kappa+1)\,dx^+\circ dx^+$ and $\nabla dx^+=\frac{2}{x^2}\,dx^+\circ dx^2\neq0$ (Section~\ref{se:gkappa}). Moreover, the Ricci operator of all these spaces is of the form $\operatorname{Ric}=\lambda\operatorname{Id}+N$, with $N\neq0$ and $N^2=0$, i.e., it is of Segre type $[(11,2)]$ in the notation of~\cite{CZ-Monatsh}, with $\lambda=0$ for the plane waves and $\lambda=-3$ for the metrics $g_\kappa$.
\end{remark}

\medskip

\subsection*{Data availability}
Data sharing not applicable to this article as no datasets were generated or analysed during the current study.

\subsection*{Funding}
Supported by projects  PID2025-175773NB-I00 (AEI/FEDER, Spain) and ED431C 2023/31  (Xunta de Galicia, Spain).

\subsection*{Conflict of interest}
The authors have no conflict of interest to declare that are relevant to this article.


\subsection*{Declaration of AI use} 
The authors used Claude (Anthropic) during the
	preparation of the manuscript for language editing and exploratory calculations.
	All mathematical arguments and computations were independently checked by the
	authors.

\end{document}